\documentclass[reqno,11pt,a4paper]{amsart}

\usepackage[utf8]{inputenc}
\usepackage[T1]{fontenc}
\usepackage{ae}
\usepackage{units}
\usepackage{icomma}
\usepackage{color}
\usepackage{graphicx}
\usepackage{cancel}
\usepackage{fullpage}
\usepackage{upgreek}
\usepackage{algorithm}
\usepackage{algorithmic}
\usepackage{type1cm}
\usepackage{eso-pic}
\usepackage[breaklinks,pdfpagelabels=false]{hyperref}
\usepackage{verbatim}
\usepackage{tikz}
\usetikzlibrary{arrows}

\usepackage{caption}
\renewcommand{\epsilon}{\varepsilon}

\newtheorem{theorem}{Theorem}[section]
\newtheorem{lemma}[theorem]{Lemma}

\newtheorem{remark}[theorem]{Remark}
\theoremstyle{definition}

\newtheorem{question}[theorem]{Question}

\renewcommand{\qed}{\hfill \mbox{\raggedright \rule{0.1in}{0.1in}}}

\numberwithin{equation}{section}
\numberwithin{theorem}{section}

\makeatletter

\def\@settitle{\begin{center}\baselineskip14\p@\relax\bfseries\Large\@title\end{center}}

\makeatother

\begin{document}

\title[]
{On $t$-stable matchings for roommates \\ Part I: Existence and algorithmic complexity}

      \keywords{Stable matching, stable roommates, $t$-stability, near stability, semiorders, NP-completeness}

      \subjclass[2020]{05C70, 91B68 (primary), 68Q17, 68Q25 (secondary)}

      \date{\today}

%      \maketitle

      \author{Peter Hegarty} \address{Department of Mathematical Sciences, Chalmers University of Technology and University of Gothenburg, 41296 Gothenburg, Sweden} 
\email{hegarty@chalmers.se}

      %\begin{center} {\sc Peter Hegarty, Damiano Ognissanti and Edvin Wedin} \end{center}
      %\begin{center} Department of Mathematical Sciences \end{center}
      %\begin{center} Chalmers University Of Technology and University of Gothenburg \end{center}
      %\begin{center} 41296 Gothenburg, Sweden \end{center}
      %\begin{center} \texttt{hegarty@chalmers.se, damiano@chalmers.se, wedin@fripost.org} \end{center}

%\author{Anders Martinsson} \address{Department of Mathematical Sciences,
%Chalmers University Of Technology and University of Gothenburg,
%41296 Gothenburg, Sweden} \email{andemar@chalmers.se}

%\author{Edvin Wedin} \address{Department of Mathematical Sciences,
%Chalmers University Of Technology and University of Gothenburg,
%41296 Gothenburg, Sweden} \email{edvinw@chalmers.se}

      %\subjclass[2000]{xxYxx.}

%      \keywords{COVID-19, vaccination, all-cause mortality, excess mortality}

%\date{\today}

\begin{abstract}
  We define and explore the notion of $t$-stability for the roommates problem. A matching is called $t$-stable if no unmatched pair would each gain at least $t$ by switching from their partners. The case $t=1$ is the usual notion of stability, and study for $t > 1$ is motivated by the classical fact that not all instances of roommates admit a stable matching. We first describe the results of an extensive literature search: this notion seems to have re-appeared, explicitly or implicitly, multiple times independently, and as yet without a consistent notation or terminology. We then formulate what we consider three natural questions and prove theorems which answer the first in full and the second in part. Results on the third, which involve probabilistic techniques, are deferred to a follow-up paper. Several AI-assisted documents have appeared in a short period at the end of November 2026 with similar results to those given here. Ours were produced independently at about the same time, also with AI assistance, but as far as we know this is the first presentation covering both existence and complexity issues, and completely written and verified by a human author. 
  \end{abstract}

%\pagebreak

\maketitle

\setcounter{equation}{0}
    %=======================================================
    %   You need the setcounter command above to reset the
        %   equation counting in each section. without it, you'd
    %   have 1.1, 1.2, 1.3, 2.4, 2.5 -- with it (you put it
    %   after each new section) you have 1.1, 1.2, 1.3, 2.1,
    %========================================================

%%%%%%%%%%%%%%%%%%%%%%%%%%%%%%%%%%%%%%%%%%%%%%%%%%%%%%%%%%%%%%%%%%%%%%%%%%%%%%
%%%%%%%%%%%%%%%
%%%%%%%%%%%%%%%%%%%%%%%%%%%%%%%%%%%%%%%%%%%%%%%%%%%%%%%%%%%%%%%%%%%%%%%%%%%%%%
%%%%%%%%%%%%%%
%%%%%%%%%%%%%
\setcounter{equation}{0}
\setcounter{section}{0}

%$\;$ \\
%$\;$ \par

\section{{\bf Introduction}}\label{sect:intro}

The Gale-Shapley algorithm \cite{GS} for finding a stable matching in a
complete bipartite graph is perhaps one of the most celebrated and most
beautiful results in all of discrete mathematics. Just as interesting, and as
Gale and Shapley already noted in their paper, stable matchings are not
guaranteed to exist in the unipartite setting, the so-called roommates problem.
On the other hand, Irving \cite{I85} showed that the decision problem for stable
matchings in a complete graph could be solved in polynomial time.  These
seminal results have spawned an enormous literature. In the case of roommates,
much of this is naturally concerned with the general idea of relaxing the
notion of stability so as to guarantee the existence of corresponding
matchings. Here
we explore one such idea which seems very simple and natural. It is not novel,
though difficult to pin down in existing literature. Our main results have not
appeared yet in a completely human-verified form -- more on that
later. 
\\
\par Let $N = 2n$ be a positive even integer. We will work in the classic
roommates setting, where each agent $v \in V = \{1,\,\dots,\,N\}$ ranks all
others, i.e.: for each $v$, there is a bijection
$\rho_v : V \backslash \{v\} \rightarrow \{1,\,\dots,\,N-1\}$. Then
$\rho_v (u)$ is called the \emph{ranking} of $u$ by $v$, and $v$ is said to
\emph{prefer} $u$ over $u'$ if $\rho_v(u) < \rho_v(u')$. 

Now let $t$ be an integer satisfying $1 \leq t \leq N-2$ and let $M$ be a
perfect matching on $V$. The partner of $u$ will be denoted $\pi(u)$.
An unmatched pair $\{u,\,v\} \not\in M$ is said to be a
\emph{blocking pair of strength $t$} if
\begin{eqnarray*}
  \min \{\rho_u(\pi(u)) - \rho_u (v), \, \rho_v(\pi(v)) - \rho_v(u) \} \geq t. %\;\;\; {\hbox{where $\{u,\,m(u)\}, \, \{v,\,m(v)\} \in M$}}.
\end{eqnarray*}
We say that $M$ is \emph{$t$-stable} if there is no blocking pair of strength
$t$. For $t=1$ this coincides with the classical notion of stability. If a
perfect matching is $t$-stable then it is trivially $t'$-stable, for any
$t' > t$. Hence, increasing $t$ means gradually relaxing the notion of
stability, which makes it increasingly likely that a randomly chosen instance
of rankings will admit a $t$-stable matching. The number $t$ is a very simple
way to measure a \emph{(relative) cost} for switching partners.

This is a known concept, but how well-known before the explosion of
AI-assisted research in recent weeks
is difficult to ascertain. It
appears to have been rediscovered multiple times independently, either
explicitly and without consistent choice of notation and terminology, or
implicitly as a special case of a wider notion. Here are some relevant
references, which we hope are representative but cannot be sure:
\begin{itemize}
\item
  For each agent $v$, $t$-stability induces a so-called
  \emph{semiorder}{\footnote{This term appears to have been first coined in \cite{L}.}} $\succ_v$ on $V \backslash \{v\}$, namely: $u \succ_v u'$ if and only
    if $\rho_v(u') - \rho_v(u) \geq t$. Every semiorder is a strict partial
    order. Thus, $t$-stability is a special case of the notion of weak
    stability for partially ordered preference lists. This latter notion dates
    back to at least 1994 for stable marriages \cite{I94}, and to at least 2002
    for stable roommates \cite{IM}.
  \item
    Several papers from 2013 discuss closely related ideas. Anshalevich, Das
    and Naamad \cite{ADN} adopt the more general context of real-valued
    utility and define a notion called \emph{additive $\alpha$-stability},
    where $\alpha$ is in general a real number. In the case of rank utilities,
    this notion is basically equivalent to $t$-stability. The term
    $\alpha$-stability (without ``additive'') also appears in Pini et al
    \cite{P}. They apply it
    in the context of integer-valued preference functions, which is only a
    slight generalization of that of rankings. Finally, Drummond and Boutilier
    \cite{DB} explicitly work with rankings and introduce the idea of an
    \emph{instability score} which, in the ``full information'' setting (as
    they define it), is equivalent to $t$-stability. Note that, of these three
    papers, only \cite{ADN} includes unipartite graphs in its discussion.
  \item
    In 2017, Afacan, Alio\u{g}ullar{\i} and Barlo \cite{AAB} introduced the
    notion of
    \emph{sticky stability} in the setting of school choice, so the classic
    asymmetrical bipartite setting. They applied it to the students,
    and in the case when all the students have the same threshold,
    it coincides with the notion of $t$-stability. In their analysis,
    schools applied just strict preferences, however. 
  \item
    In 2019, Chen, Skowron and Sorge \cite{CSS} introduced the term
    \emph{local $d$-near stability}, which is equivalent to $(d+1)$-stability.
    They explicitly acknowledge its relationship to the terms introduced in the
    three papers from 2013 above, though not to the partial order framework of
    older vintage. Their paper only concerns stable marriage however.
  \item
    Finally, in 2025, Fanelli and Moscardelli \cite{FM} used the term
    \emph{$k$-stability}, which is exactly the same as $t$-stability, just with
    a different letter{\footnote{Our choice of letter is motivated by the
        term ``threshold'', for reasons which hopefully will become clear to
        the reader in due course.}}. Their paper is also specifically concerned
    with stable roommates, and is for our purposes by far the most directly
    relevant precedent we have located in the existing literature. Our first
    literature searches completely missed it, however, and we were unaware of
    its existence until much of the work described below had already been
    completed. The reason for this is likely that Fanelli--Moscardelli do not
    cite any of the previous works listed above. Indeed, in their introduction
    they describe $k$-stability as ``our key conceptual contribution'' and
    they do not mention equivalent notions in
    earlier literature. This is nevertheless understandable since, as seems
    clear from the above discussion, the literature before 2025 had not settled
    on any consistent choice of notation and terminology for this specific
    notion. One purpose of our paper is to hopefully rectify that. Even the
    sketch of existing literature just presented would have been impossible for
    us without AI assistance. 
  \end{itemize}

  There are three questions about $t$-stability, in the simplest, classical
  context of roommates with complete preference lists, which stand out for us
  as natural to consider:

  \begin{question}\label{quest:one}
    For each $n \geq 2$, let $2 \leq \tau(n) \leq 2n-2$ be the smallest integer
    $\tau$
  such that every instance of the roommates problem on $N = 2n$ agents has a
  $\tau$-stable matching. What is $\tau(n)$ ?
  \end{question}

  \begin{question}\label{quest:two}
  Let $t(n)$ be any function which is computable in
  polynomial time. What is the computational complexity of the decision problem
  for $t(n)$-stability in $K_{2n}$ ? In particular, what is the answer when
  $t(n) = t=2$ ? For $t=1$, we have the classical polynomial time algorithm
  of Irving \cite{I85}.
  \end{question}

  \begin{question}\label{quest:three}
  Given a function $T(n)$, let $P_{T,\,n}$ be the
  probability that a uniformly random instance of roommates on
  $K_{2n}$ has a $T(n)$-stable matching. How fast does $T(n)$ need to grow to
  guarantee that $P_{T,\,n} \rightarrow 1$, as $n \rightarrow \infty$ ? It
  was long conjectured \cite{GI}
  that $T(n)$ could not be constant at $t=1$, in other
  words that almost every instance of roommates on $K_{2n}$ has no stable
  matching. Two recent preprints claim to settle this \cite{CM, YS}. So what
  about $t=2$, for example ?
\end{question}

Questions \ref{quest:one} and \ref{quest:two} are posed explicitly in
\cite{FM}, the former in a
version which also includes an odd number of roommates
(see Remark \ref{rem:odd} below). We could find no
  earlier source than that. They have no results on Question \ref{quest:two},
  but with
  Question \ref{quest:one}
  they verify that $\tau(2) = 2$ and $\tau(3) = 3$ by exhaustive search,
  prove that $\tau(n) \leq n$ and conjecture equality for all $n$. We have not
  located any mention of Question \ref{quest:three} in the literature.

  The Fanelli--Moscardelli conjecture (also in a form which includes an odd
  number of
  roommates) appears to have been uploaded to a \texttt{DeepMind} repository of
  open problems{\footnote{\texttt{https://github.com/google-deepmind/formal-conjectures/issues/7848}}} on November 8. There then appears to have been a flurry
    of AI-assisted activity in a short period from Nov. 27 to Dec. 2, after
    which the \texttt{DeepMind} repository changed the status of the conjecture
    to closed. A \texttt{MathWorld} entry gives the details of these events{\footnote{\texttt{https://mathworld.wolfram.com/StableRoommateProblem.html}}} and
        links to four relevant documents{\footnote{Since none of these four documents appears to be associated with any traditional publication outlet (a journal paper or an \texttt{arXiv} preprint), we do not provide citations for them in the bibliography, and instead refer the reader to the \texttt{MathWorld} page for references.}}, with authors Kumar (Nov 27), Zheng (Nov 28), Chen (Nov 29) and
        Sai Smaran (Dec 2). The first two of these included only an
        abstract plus Lean files, with no indication of human verification.
        Chen's document was available as a pdf and he took full responsibility
        for its contents. Smaran's paper was also available as a pdf, but he
        only claimed ``partial understanding''. Kumar's paper only dealt with
        odd numbers of roommates, but its result sufficed to disprove the
        Fanelli--Moscardelli conjecture as they stated it. The results in the
        other three papers combined yield the following:

        \begin{theorem}\label{thm:A}
          $\tau(2) = 2$, $\tau(3) = 3$ and $\tau(n) = n-1$ for all $n \geq 4$.
        \end{theorem}

        Chen's results on their own were weaker and only yielded
        $\tau(n) \in \{n-1, \, n\}$ for general $n$: given that
        $\tau(n) \leq n$ was
        already proven in \cite{FM}, this means that Chen proved that
        $\tau(n) \geq n-1$ for all $n$.

        We became aware of
        the above AI-assisted results, via the \texttt{MathWorld} entry, on
        Dec. 4, which was two days after our own AI-assisted proof was
        produced. On Dec. 8, Zheng published a traditional preprint at
        \texttt{SSRN}
        \cite{Z} which includes a full proof of Theorem \ref{thm:A},
        though the extent of human verification remains unclear to us.
        We will give a full proof of Theorem \ref{thm:A} in Sections
        \ref{sect:exist} and \ref{sect:exist2} below,
        which we think is still worthwhile, given
        that it is entirely written by the author. 
        \\
        \par Turning to Question \ref{quest:two},
        let $t$-SR be shorthand for the decision
        problem for existence of a $t$-stable matching in the roommates
        problem on $K_{2n}$. On Dec. 3, \texttt{Claude} finalized a proof of
        the following result. 

        \begin{theorem}\label{thm:B}
          Let $\varepsilon > 0$. Let $t = t(n)$ be a function which is
          computable in polynomial time and such that
          $2 \leq t(n) \leq n - n^{\varepsilon}$ for all $n \geq n_0$.
          Then $t(n)$-SR is NP-complete.
        \end{theorem}

        Note that the input has size $\Theta(n^2)$ and that
        membership in NP is trivial, for any $\tau$.
        We will present a full proof of this result in Section
        \ref{sect:decision}, which is also entirely written by the author.
        On Dec. 5, we
        became aware of a \texttt{github} repository run by an anonymous user
        called
        \texttt{alexgaoth}{\footnote{\texttt{https://github.com/alexgaoth/roommates-threshold-lean}}}. It contains a sequence of commits from Dec. 1--3, the
        last of which yields something similar to Theorem \ref{thm:B}. There is,
            however, no prose document (only a Lean formalization) and no human
            author, and no evidence whatsoever of human verification. Thus, at
            the time of writing, a full hand proof of Theorem \ref{thm:B} also
            seems worthwhile.
            \\
            \par We defer presentation of our results regarding
            Question \ref{quest:three},
            which were AI-produced by Dec. 5, to a follow-up paper. There are
            several reasons for this: (i) This paper would otherwise be too
            long; (ii) Question \ref{quest:three}
            requires rather different methods, namely from
            probability theory, than the first two; (iii) As we said above, we
            have as yet found no evidence of it being tackled in the literature.
            Of course, in the current environment, this could change at any
            moment.
            \\
            \par The rest of the paper is organized as follows. Theorem
            \ref{thm:A} is proven in Sections \ref{sect:exist}
            and \ref{sect:exist2}. In the former we prove that
            $n-1 \leq \tau(n) \leq n$ and in the latter the upper bound
            $\tau(n) \leq n-1$. The  
            material in Section \ref{sect:exist} is already covered by the
            union of \cite{FM} and Chen's Nov. 29 paper. We present it both
            for the sake of completeness and because it introduces key
            ideas, in particular the importance
  of the basic structure that hinders stability in the unipartite setting, and
  which already appears in the original Gale-Shapley paper: a \emph{core} of 4
  agents, one of whom is persona non grata (ranked lowest by all others), while
  the other three have cyclical internal preferences. The lower bound
  is a far greater technical challenge. Our overall strategy in Section
  \ref{sect:exist2} has much in common with that of Zheng \cite{Z},
  though our work is completely
            independent of his. 
            We prove Theorem \ref{thm:B}
            in Section \ref{sect:decision}, and we do not know how
            closely our approach tracks with that in the anonymous
            \texttt{github} entry mentioned above. At the end of
            Section \ref{sect:decision}, we discuss remaining issues
            regarding Question \ref{quest:two}, which even 
            with AI assistance we have not yet been able to resolve. Section
            \ref{sect:AI} is our AI-statement, which complements the remarks
            already made above. By the time our preprint appears, these
            remarks may well already be out of date.

        \vspace{3mm}

  \section{{\bf Proof that $n-1 \leq \tau(n) \leq n$}}\label{sect:exist}

  $\;$ \\
  {\sc Step 1:} $\tau(n) \leq n$ for all $n$.
  \\
  \\
  \emph{Proof.} Fix $n$ and an instance of roommates on $2n$
  agents. We need to show there exists an $n$-stable perfect matching. Let
  $H$ be the \emph{mutual top $(n-1)$-graph}, whose vertices are the $2n$ agents
  and where $\{u,\,v\}$ is an edge if and only if
  $\max\{\rho_u (v), \, \rho_v (u)\} \leq n-1$. Let $M_H$ be a maximum matching
  of $H$ and let $U$ be the collection of unmatched agents. Let $M_U$ be any
  perfect matching of $U$ and set $M := M_H \cup M_U$.
  We claim that $M$ is $n$-stable. 

  Suppose not, and hence that there is an unmatched pair $\{u,\,v\}$ which
  blocks with strength at least $n$. Thus, both $u$ and $v$ would gain at least
  $n$ by switching from
  their current partners to one another. On the one hand, this
  means neither $u$ nor $v$ can be matched in $M_H$, on the other that
  the edge $\{u,\,v\}$ must belong to
  $H$. This contradicts $M_H$ being a maximum matching of $H$.
  \qed
  $\;$ \\ \\
  {\sc Step 2:} $\tau(2) = 2$.
  \\
  \\
  After Step 1, it just remains to show
  there is an instance on $4$ agents which has no stable
  matching. The 4-agent structure in \cite{GS} shows this. As a reminder, if
  the agents are called $1,\,2,\,3,\,4$, then the ranking lists are
  \begin{eqnarray}\label{eq:core2}
    1: \; 2,\,3,\,4 \;\;\;\;\;\;\;\;\; 2: \; 3,\,1,\,4 \;\;\;\;\;\;\;\;\; 3: \; 1,\,2,\,4 \;\;\;\;\;\;\;\;\; 4: \; {\hbox{arbitrary}}.
  \end{eqnarray}
  {\sc Step 3:} $\tau(3) = 3$.
  \\
  \\
  We need to give an example of an instance on $6$ agents with no $2$-stable
  matching. The idea is to take the structure in (\ref{eq:core2}) and add a
  \emph{couple} of mutual favourites. To ease understanding, let's denote the
  $4$ core agents by $a,\,b,\,c,\,d$, where $d$ is persona
  non grata, and the couple by $0,\,1$. Preference lists are as follows:

  \begin{table}[ht!]
    \begin{center}
      \begin{tabular}{|c|c|c|c|c|c|} \hline
        $\;$ & $1$ & $2$ & $3$ & $4$ & $5$ \\ \hline \hline
        $a$ & $b$ & $1$ & $c$ & $0$ & $d$ \\ \hline
        $b$ & $c$ & $0$ & $a$ & $1$ & $d$ \\ \hline
        $c$ & $a$ & $1$ & $b$ & $0$ & $d$ \\ \hline
        $d$ & $a$ & $b$ & $c$ & $0$ & $1$ \\ \hline
        $0$ & $1$ & $a$ & $b$ & $c$ & $d$ \\ \hline
        $1$ & $0$ & $b$ & $a$ & $c$ & $d$ \\ \hline
      \end{tabular}
    \end{center}
    \end{table}

    We can do a case-by-case analysis to show that, for every perfect matching
    $M$ of the $6$ agents, there is a blocking pair of strength $2$. Fix $M$
    and, for an agent $u$, set $r_u := \rho_u(\pi(u))$.
    \\
    \\
    \emph{Case 1:} $\{0,\,1\} \in M$. Then the core agents $a,\,b,\,c,\,d$ are
    matched internally. This group rank one another internally as in
    (\ref{eq:core2}) and these internal rankings are now interleaved with $0$
    and $1$. Hence, any blocking pair among these four now blocks with strength
    $2$.
    \\
    \\
    \emph{Case 2:} $\{0,\,1\} \not\in M$. If $\min \{r_0, \, r_1\} \geq 3$ then
    $\{0,\,1\}$ would block with strength $2$. This leaves two subcases.
    \\
    \\
    \emph{Subcase 2.0:} $r_0 = 2$, so $\{0,\,a\} \in M$. Thus $r_a = 4$. A
    priori, there are only three ways we could match the remaining four agents:
    \begin{itemize}
    \item
      $\{b,\,c\}, \, \{d,\,1\} \in M$. Then $r_1 = 5$ and $\{a,\,1\}$ blocks
      with strength $2$.
    \item
      $\{b,\,d\}, \, \{c,\,1\} \in M$. Then $r_b = 5$ and $\{a,\,b\}$ blocks
      with strength $2$.
    \item
      $\{b,\,1\}, \, \{c,\,d\} \in M$. Then $r_b = 4$ and $r_c = 5$, so
      $\{b,\,c\}$ blocks with strength $2$.
    \end{itemize}
   $\;$ \\
   \emph{Subcase 2.1:} $r_1 = 2$ and $r_0 > 2$, so $\{1,\,b\} \in M$ and
   $\{0,\,a\} \not\in M$. This leaves a priori only two options for how to
   match amongst $a,\,c,\,d,\,0$. Note that $r_b = 4$. 
    \begin{itemize}
    \item
      $\{a,\,c\}, \, \{d,\,0\} \in M$. Then $r_0 = 5$ and $\{0,\,b\}$ blocks
      with strength $2$.
    \item
      $\{a,\,d\}, \, \{c,\,0\} \in M$. Then $r_a = 5$, $r_c = 4$ and
      $\{a,\,c\}$ blocks with strength $2$.
    \end{itemize}
    \qed
$\;$ \\ \\
    {\sc Step 4:} $\tau(n) \geq n-1$ for all $n$.
    \\
    \\
    \emph{Proof.} By previous steps, we may assume $n \geq 4$. Let $m = n-2$.
    We must provide an instance of $2n$ roommates in which there is no
    $m$-stable matching. Our construction will consist of $4$ core agents
    $a,\,b,\,c,\,d$ and $m$ couples, indexed by the elements of
    $\mathbb{Z}_{2m}$, the integers modulo $2m$. The rankings are defined as
    follows:
    \\
    \\
    \emph{Core rankings:} Internally, the four core agents rank one another as
    follows:
    \begin{eqnarray}\label{eq:core}
      a: \;\;\; \rho_a(b) = 1, \;\;\; \rho_a(c) = n, \;\;\; \rho_a(d) = 2n-1, \\ \nonumber
      b: \;\;\; \rho_b(c) = 1, \;\;\; \rho_b(a) = n, \;\;\; \rho_b(d) = 2n-1, \\ \nonumber
      c: \;\;\; \rho_c(a) = 1, \;\;\; \rho_c(b) = n, \;\;\; \rho_c(d) = 2n-1, \\ \nonumber
      d: \;\,\; {\hbox{arbitrary}}.
    \end{eqnarray}
    Each core agent then fills the remaining $2m$ positions in its list in any
    order, independent of all other core agents.
    \\
    \\
    \emph{Couple rankings:} Denote the elements of $\mathbb{Z}_{2m}$ by
    $0,\,1,\,\dots,\,2m-1$ and let $\oplus$ denote addition modulo $2m$. Each
    $x \in \mathbb{Z}_{2m}$ ranks the core agents $a,\,b,\,c,\,d$ last, but
    otherwise in any internal order and independent of all other coupled
    agents. Its ranking of the other $2m-1$ coupled agents is
    \begin{eqnarray}\label{eq:couples}
      x: \;\;\; x\oplus m, \, x \oplus 1, \, x \oplus 2, \, \dots,\, x \oplus (m-1), \, x \oplus (m+1), \, \dots, \, x \oplus (2m-1).
    \end{eqnarray}
    Thus the $m$ couples are the pairs $\{x,\,x\oplus m\}$,
    $x=0,\,1,\,\dots,\,m-1$. Each couple are mutual favourites. We say that
    $x_2$ is \emph{acceptable} to $x_1$ if
    $x_2 \in \{x\oplus 1,\,\dots,\,x\oplus m\}$. Note that (\ref{eq:couples})
    implies there are no mutually acceptable pairs, other than couples. 
    \\
    \par Let $M$ be a perfect matching. An immediate observation, which
    generalizes
    previous steps, is that there must be a blocking pair of strength $n-1$
    (more than the required $n-2$) if the core agents are matched internally.
    So we can assume this is not the case. In particular, at least one couple
    must be \emph{split}, i.e.: not matched to one another.

    First suppose there is a split couple $x, \, x\oplus m$, neither of which
    gets an acceptable partner. Then it is clear that the pair
    $\{x,\,x\oplus m\}$ blocks with strength at least $m = n-2$. So we may
    assume at least one member of each split couple gets an acceptable partner.
    Let $k$ be the number of split couples,
    $S$ the set of split agents and $P \subseteq S$ the set of split agents who
    find their partners acceptable. Thus $|S| = 2k$ and we may assume
    $k \geq 1$, $|P| \geq k$. However, since there are no mutually
    acceptable coupled agents, bar couples,
    $x \mapsto \pi(x)$ is an injection from $P$ to $S \backslash P$. Thus
    $|P| = k$ and the
    members of $S$ are matched internally. But so are those of
    $\mathbb{Z}_{2m} \backslash S$, since by definition these consist of
    non-split couples. This means that the core agents are matched internally
    after all, a contradiction.
    \qed
    %$\;$ \\ \\
    %{\sc Step 5:} $t(n) = n-1$ for all $n \geq 4$. 
    
    \begin{remark}\label{rem:odd}
      Let $K(m)$ denote the smallest $t$ such that every instance of roommates
      on $m$ agents has a $t$-stable matching. Here $m$ can be odd, and an
      unmatched agent $u$ is assigned $r_u = m$. Consider the construction in
      Step 4 on $2n+2$ agents, $n \geq 3$,
      in which all the coupled agents also rank $d$
      last. Any maximum matching on the remaining $2n+1$ agents corresponds to
      a perfect matching on all $2n+2$ in which the unmatched agent in the
      former instance is matched with $d$ in the latter. It follows that
      $K(2n+1) \geq n$ for every $n \geq 3$.

      Conversely, any instance with $2n+1$ agents can be extended to one on
      $2n+2$ agents by adding such an agent $d$: someone whom everyone else
      ranks
      last. In the next section, we will prove that $K(2n+2) \leq n$, so this
      ``trick'' implies that $K(2n+1) \leq n$ also. Hence, it will follow
      immediately that $K(m) = \lfloor \frac{m-1}{2} \rfloor$ for all
      $m \geq 7$. This trick for extending from even to odd values of $m$ is
      also noted explicitly elsewhere, e.g.: in \cite{Z}. The notation
      $K(\cdot)$ also appears in other papers. 
    \end{remark}

    \vspace{3mm}

\section{{\bf Proof of upper bound: $\tau(n) \leq n-1$ for all $n \geq 4$}}\label{sect:exist2}

Throughout this section, $n \geq 4$. We must prove that every instance of
roommates on $K_{2n}$ has an $(n-1)$-stable matching.
\\
\par We first need to fix a bunch of notation and terminology. Choose $n$, an
instance $\{\rho_u(v)\}$, $u,\,v = 1,\,\dots,\,2n$, $u \neq v$, on $K_{2n}$
and a perfect matching $M$ of the $2n$ agents.
\begin{itemize}
\item
  To avoid cumbersome set notation, pairs of agents will usually be denoted
  $uv$. When the order matters, this will be explicitly stated.
\item
  An unmatched pair $uv$ that blocks with strength at least $n-1$ will
  from now on simply be called a \emph{blocking pair (for $M$)}: thus, blocking
  with lower strength doesn't count, it doesn't ``block'' $M$ being
  $(n-1)$-stable. An agent $u$ will be said to \emph{block} $M$ if it is a
  member of some blocking pair. 
\item
  An agent $u$ will be called \emph{happy} if $\rho_{u}(\pi(u)) \leq n-1$.
  A happy agent cannot be a member of a blocking pair. 
\item
  We denote by last$(u)$ the agent ranked lowest by $u$, thus
  last$(u) = v \Leftrightarrow \rho_u (v) = 2n-1$. An agent $u$ will be called
  \emph{miserable} if matched with ${\hbox{last}}(u)$.
\item
  For distinct agents $u, \, v$, the \emph{window} of $u$ with respect to $v$,
  denoted win$(u|v)$, consists of the first
  $\min\{\rho_u (v) + n-2, \, 2n-1\}$ agents in $u$:s ranking. If $u$ is
  matched in $M$ to an agent $w \neq v$ such that $w \in {\hbox{win}}(u|v)$,
  then $uv$ cannot be a blocking pair, as $u$ would gain at most $n-2$ by
  switching to $v$. 
    \end{itemize}

    We now summarize the overall strategy of the proof in four stages.
    \\
    \\
    {\sc Stage 1 (reduction)}: Given an instance on $K_{2n}$, let $H$ be the
    subgraph whose edges consist of those pairs $uv$ who would
    form a happy couple, i.e.: $\max \{\rho_u (v), \, \rho_v (u)\} < n$. Choose
    a maximum matching (that is, a matching of maximum size) $M_H$ of $H$. Let
    $W \subseteq \{1,\,\dots,\,2n\}$ be the set of vertices covered by $M_H$,
    and set $U = W^c$. If $U$ were empty, then $M_H$ would already be an
    $(n-1)$-stable matching. Otherwise, we perform a sequence of reductions
    such that, at each step, either we can find an $(n-1)$-stable matching or
    we can continue the reduction.
    \begin{itemize}
    \item
      First, we eliminate $|U|=2$.
    \item
      Assuming $|U| \geq 4$, with the help of Tutte's theorem we reduce to
      where there must be a vertex $x \in U$ which is ranked last by every
      other member of $U$. This indicates the presence of a
      ``core-like structure'' in $U$.
    \item
      This suggests a basic \emph{test family} {\bf (T)} of perfect matchings,
      which just consist of $M_H$, plus some pairing of the elements in $U$.
      Either some member of {\bf (T)} is $(n-1)$-stable, or we continue to
      Stage 2. It turns out, perhaps unsurprisingly, that from now on, special
      attention has to be paid to miserable agents, in particular whoever is
      paired with $x$. 
    \end{itemize}

    In subsequent stages, the basic idea is to try to ``repair'' a member $M$
    of {\bf (T)} by
    performing \emph{swaps}. The basic swap replaces an edge of $M_H$
    with two edges crossing from its ends into $U$, and then rearranges things
    \emph{inside} $W$ and $U$ so that we still have a perfect matching. It
    turns out we can always find an $(n-1)$-stable matching in which at
    most two edges cross from $W$ to $U$. 
    \\
    \\
    {\sc Stage 2:} As preparation for the swap analysis, we need a structure
    theorem which is a slight variation on a classical result of Sumner
    \cite{S}. This is Theorem \ref{thm:sumner} below.
    \\
    \\
    {\sc Stage 3:} We complete the proof when $|U| = 4$. After
    establishing that $U$ really is a 4-agent ``core'' in all residual
    structure, we introduce in turn three families {\bf (R1)}, {\bf (R2)} and
    {\bf (R3)} of
    ``repaired'' matchings. The family {\bf (R2)} is needed when
    $H[W] = M_H$ has no more edges, in which case the structural result in
    Stage 2
    gives no information. The family {\bf (R3)} handles remaining cases. 
    Each of {\bf (R2)} and {\bf (R3)} is analyzed
    under the assumption that {\bf (R1)}
    fails to yield an $(n-1)$-stable matching. 
    \\
    \\
    {\sc Stage 4:} We complete the proof when $|U| \geq 6$, following the same
    general approach as in Stage 3. Now the first step is more technical, but
    establishes a generalized ``core-like structure'' for $U$. We then
    introduce two families {\bf (R4)} and {\bf (R5)}, which are close analogues
    of {\bf (R1)} and {\bf (R3)} respectively. We have no need for an analogue
    of {\bf (R2)} in Stage 4, and the argument finally becomes simpler than in
    Stage 3. This is because the treatment of {\bf (R3)} and {\bf (R5)}
    involves a counting argument, and there is more slack when $U$ is bigger
    and not a rigid 4-agent core.
    % It is the very rigidity of the core, however, which makes the repair
    %process
    %more intricate. When $|U| \geq 6$, we have more options for ``protecting''
    %members of $U$ from being so unhappily matched that they could block a
    %repaired matching. 
    \\
    \par We now present the full analysis.

    \subsection*{Stage 1.} Fix $n$ and an instance on $K_{2n}$.  Let
    $H, \, M_H, \, W$ and $U$ be as defined above. Since we'll often have to
    deal with pairs $u, \, v$ of agents where $\rho_u (v) = n$, we will denote
    this as the more reader-friendly nth$(u) = v$. Recall also that
    last$(u) = v$ means that $\rho_u(v) = 2n-1$. When the matching $M$ is
    fixed, we may write $r_u = \rho_u (\pi(u))$. 

     \begin{lemma}\label{lem:block}
       Let $M$ be any perfect matching and suppose $uv$ is a blocking
       pair. Then
       \par (i) $ \max \{\rho_u (v), \, \rho_v (u)\} \leq n$.
       \par (ii) If neither $u$ nor $v$ is miserable, then $uv \in H$
       and neither is happy.
       \par (iii) If $uv \not\in H$ and $u$ is miserable, then either
       $v = {\hbox{nth}}(u)$ or $v$ is miserable and $u = {\hbox{nth}}(v)$.
     \end{lemma}

     \begin{proof}
       Part (i) is a necessary condition for blockage with strength at least
       $n-1$. If $u$ is not miserable, then $r_u \leq 2n-2$ and, since
       $uv$ blocks, $\rho_u(v) \leq (2n-2)-(n-1) = n-1$, so $u$ would be
       happy with $v$. The same applies vice versa, which confirms (ii).
       Similarly, if $u$ is miserable and $uv \not\in H$, then either
       $u$ would be unhappy with $v$, which implies $v = {\hbox{nth}}(u)$, or
       $v$ would be unhappy with $u$ despite gaining at least $n-1$ by
       switching from $\pi(v)$ to $u$, which would imply $v$ is miserable.
       \end{proof}
     
        \begin{lemma}\label{lem:pair}
          Fix a choice of $M_H$, and hence of $W, \, U$. Let $P$ be a perfect
          matching of $U$. Then $M = M_H \cup P$ is $(n-1)$-stable unless some
          miserable $u \in U$ satisfies
          \par (i) $v = {\hbox{nth}}(u) \in U$,
          \par (ii) $v \neq \pi(u)$,
          \par (iii) $\rho_v (u) \leq r_v - (n-1)$.
          \\
          In particular, $M$ is $(n-1)$-stable if no $u \in U$ is miserable, or
          if $|U| = 2$.
        \end{lemma}

        \begin{proof}
          Since $M$ extends $M_H$, no member of a blocking pair $uv$ can
          lie in $W$, since all elements of $W$ are happy. But then neither can
          $uv$ lie in $H$, because $M_H$ is a maximum matching of $H$.
          By Lemma \ref{lem:block}, we can thus assume without loss of
          generality that $u$ is miserable and that $v = {\hbox{nth}}(u)$,
          which establishes parts (i) and (ii). But $v$ must also gain at
          least $n-1$ by switching to $u$, which establishes (iii). If
          $|U| = 2$, then (i) and (ii) can't both hold, and so $M$ must be
          $(n-1)$-stable.  
          \end{proof}

          From now on, we can assume $|U| \geq 4$. Let $F$ denote the subgraph
          of $K_{2n}$ consisting of all edges $\{u, \, {\hbox{last}}(u)\}$. For
          each such edge, $u$ is called its \emph{owner}. Such an edge has two
          owners if and only if they rank one another last. So a priori,
          $|F| \leq 2n$.
          The next is the crucial step in the Stage 1 reductions. 
          
    \begin{lemma}\label{lem:tutte}
      If every perfect matching on $U$ must contain an edge from $F$, then one
      of the following holds:
      \par (T1): Some $x \in U$ is $F$-adjacent to every other vertex in $U$.
      \par (T2): $|U| = 4$ and three vertices of $U$ satisfy last$(a) = b$,
      last$(b) = c$ and last$(c) = a$.
    \end{lemma}

    \begin{proof}
      Let $G$ be the complete graph on $U$ minus its $F$-edges. By assumption,
      $G$ has no perfect matching. Hence, Tutte's theorem implies there exists
      a subset $S$ of $U$ such that the induced subgraph $G_{U \backslash S}$
      contains at least $|S| + 1$ odd components. Note that since $|U|$ is
      even, there must be at least $|S| + 2$ odd components, by parity. Let
      there be $k$ components in total, $k \geq |S| + 2 \geq 2$, of sizes
      $c_1,\,\dots,\,c_k$ so that $\sum c_i = |U| - |S| := m$, say.
      Since $G$ was the complete graph on $U$ minus only $F$-edges, every pair
      of vertices in different components of $G_{U \backslash S}$ corresponds to
      an $F$-edge owned by some member of $U \backslash S$. Thus, $\sum_{i < j} c_i c_j \leq m$. But
      \begin{eqnarray*}
        \sum_{i < j} c_i c_j = \frac{1}{2} \sum_{i \neq j} c_i c_j = \frac{1}{2} \sum_{i=1}^{k} c_i (m-c_i) \geq \frac{1}{2} k(m-1),
      \end{eqnarray*}
      and so $k(m-1) \leq 2m$. Since $m \geq k \geq |S| + 2 \geq 2$, this
      leaves only two possibilities:
      \par \emph{Case 1:} $m=k=3$, $|S| = 1$. Then $G_{U \backslash S}$ has three
      components, all singletons, so $|U| = 4$. The three $F$-edges between
      these singletons must have three different owners, which implies the
      3-cycle arrangement of (T2).
      \par \emph{Case 2:} $k=2$, $|S| = 0$. Thus $G$ itself has two odd
      components. But their sizes still satisfy $c_1 c_2 \leq c_1 + c_2$, which
      means some $c_i = 1$. This implies (T1). 
\end{proof}

We can now eliminate (T2). Suppose it holds, with $U = \{s,\,a,\,b,\,c\}$.
There are three possible pairings of the elements of $U$, which we denote
$P_a, \, P_b, \, P_c$, where $P_u$ denotes that $s$ is paired with $u$. At most
one of these can pair $s$ with last$(s)$, so WLOG suppose neither $P_a$ nor
$P_b$ does so.

In $P_a$, it follows that only $b$ is miserable. By Lemma \ref{lem:pair},
$M_H \cup P_a$ would be $(n-1)$-stable unless
$t = {\hbox{nth}}(b) \in \{a, \, s\}$ and $\rho_t (b) \leq r_t - (n-1)$. But
then $t$ can't be $a$, since $b = {\hbox{last}}(a)$, so $t=s$ and
\begin{eqnarray}\label{eq:T2a}
  \rho_s (b) \leq \rho_s (a) - (n-1).
\end{eqnarray}
A similar analysis for $P_b$ implies that $M_H \cup P_b$ would be
$(n-1)$-stable unless nth$(c) = s$ and
\begin{eqnarray}\label{eq:T2b}
  \rho_s (c) \leq \rho_s (b) - (n-1).
\end{eqnarray}
But (\ref{eq:T2a}) and (\ref{eq:T2b}) can both hold only if
$\rho_s (c) = 1$ and $\rho_s (a) = 2n-1$. The latter contradicts the assumption
that $a \neq  {\hbox{last}}(s)$.
\\
\par From now on we can assume (T1) holds. Let $O := U \backslash \{x\}$ and
$y := {\hbox{last}}(x)$. Note that (T1) does not say, a priori, that $y \in O$.
This motivates the remaining steps of the reduction in Stage 1.
\\
\par Suppose $y \in O$ and last$(y) \neq x$. Let $P$ be any perfect matching on
$U$ which pairs $x$ with $y$. Since (T1) holds, only $x$ is miserable. But
$t = {\hbox{nth}}(x)$ can't satisfy all the conditions of Lemma \ref{lem:pair}
since $t \in U$ implies that $x ={\hbox{last}}(t)$, by (T1). Thus either
$y \not\in O$ or last$(y) = x$. In either case, every element of $O$ ranks $x$
last.

Now suppose $x$ is not isolated in the graph $H$, that is, suppose
$xz \in H$, for some $z$. Since everyone in $O$ ranks $x$ last, we must
have $z \in W$. Suppose $z$ is matched to $z'$ in $M_H$. Let
$M'_H := (M_H \backslash \{zz'\}) \cup \{xz\}$. Then $M'_H$ is also a
maximum matching on $H$, with corresponding sets
$W' = (W \backslash \{z'\}) \cup \{x\}$ and $U' = O \cup \{z'\}$. Since $x$ has
been moved out of $U'$, at most one $F$-edge, namely that owned by $z'$, can
possibly lie inside $U'$. Since $|U'| = |U| \geq 4$, there must therefore exist
some perfect matching $P'$ of $U'$ which avoids $F$-edges. Then $M'_H \cup P'$
would be $(n-1)$-stable, by Lemma \ref{lem:pair}.

We have reduced to the following, which we call the \emph{residual} setup:
\\
\\
{\bf (Res)}: \emph{$|U| \geq 4$, (T1) holds for some $x \in U$, every other
  element of
  $U$ ranks $x$ last and $x$ is an isolated vertex in the graph $H$ of pairs
  who would be happily matched.}
\\
\\
Under these conditions, the basic test family ({\bf T}) consists of matchings
$M = M_H \cup P$, where $P$ is some perfect matching of $U$. In Stages 3 and 4,
we will introduce other families in case every possible member of ({\bf T})
fails to be $(n-1)$-stable and needs to be ``repaired''. But first we need a
structural result. 

\subsection*{Stage 2} A graph is said to be \emph{randomly matchable} if every
matching in it extends to a perfect matching. Sumner \cite{S} proved the
following:

\begin{theorem}\label{thm:sumner}
  If $G$ is a connected, randomly matchable graph, then either $G = K_{2m}$ or
  $G = K_{m,\,m}$ for some $m \geq 1$.
\end{theorem}

Let $\mathcal{W}$ be any non-empty set with $|\mathcal{W}|$ even. Let
$\mathcal{H}[\mathcal{W}]$ be any graph on the vertex set $\mathcal{W}$ which
possesses a perfect matching. Let $\mathcal{M} = \mathcal{M}_{\mathcal{H}}$ be
any such perfect matching. For each $w \in \mathcal{W}$, define
\begin{eqnarray*}
  D(w) = D_{\mathcal{H}}(w) = \{v \in \mathcal{W}: v \neq w \; {\hbox{and $\mathcal{W} \backslash \{v,\,w\}$ has a perfect matching in $\mathcal{H}[\mathcal{W}]$}} \}.
\end{eqnarray*}

\begin{lemma}\label{lem:exch}
  Let $G$ be any graph on a vertex set $V$, which possesses a perfect matching.
  Suppose that, for each pair $a, \, b$ of distinct vertices of $G$, if the
  induced subgraph on $V \backslash \{a,\,b\}$ has a perfect matching, then
  $\{a,\,b\}$ is an edge of $G$. Then $G$ is randomly matchable.
\end{lemma}

\begin{proof}
  Let $M$ be any matching on $G$. We need to show that $M$ extends to a perfect
  matching of $G$. Since we know $G$ has at least one perfect matching, we can
  choose one, $P$ say, for which $|P \cap M|$ is maximal. If $M \subseteq P$,
  we're done. Otherwise, let $xy$ be an edge of $M \backslash P$. Since
  $P$ is perfect, there exist vertices $x', \, y'$ such that
  $xx', \, yy' \in P$. Let
  $P' = (P \cup \{xy\}) \backslash \{xx', \, yy'\}$. Then $P'$
  is a perfect matching of the induced subgraph on $V \backslash \{x',\,y'\}$,
  so by the hypothesis of the lemma, $x'y' \in E(G)$. Now let
  $P'' = P' \cup \{x'y'\}$. Then $P''$ is a perfect matching of $G$ for
  which $|P'' \cap M| \geq |P \cap M| + 1$, a contradiction.
  \end{proof}

  Our structure theorem is an immediate consequence of Theorem \ref{thm:sumner}
  and Lemma \ref{lem:exch}. Denote by $N(w) = N_{\mathcal{H}}(w)$ the
  neighbourhood of a vertex $w$ in $\mathcal{H}[\mathcal{W}]$. 

  \begin{theorem}\label{thm:struct}
    Let $\mathcal{W}$ and $\mathcal{H}[\mathcal{W}]$ be as above and suppose
    $D(w) \subseteq N(w)$ for every $w \in \mathcal{W}$. Then
    \par (i) $\mathcal{H}[\mathcal{W}]$ is randomly matchable.
    \par (ii) $D(w) = N(w)$ for every $w \in \mathcal{W}$.
    \par (iii) Every component of $\mathcal{H}[\mathcal{W}]$ is either a
    complete graph or a complete bipartite graph. In particular, for every $w$,
    $e(w) := 2 {\hbox{deg}}(w) - |C_w| \geq 0$, where $C_w$ is the component of
    $w$.
  \end{theorem}

  From now on, we assume we are in the residual setup. We will always reserve
  the letter $x$ for the universally unpopular element of $U$ and
  $y = {\hbox{last}}(x)$. 
    
\subsection*{Stage 3 (the case $|U| = 4$)} For an agent $u$, let
  \begin{eqnarray*}
    A_u = \{ v : 2 \leq \rho_u (v) \leq n-1\}, \;\;\; B_u = \{ v : n+1 \leq \rho_u (v) \leq 2n-2 \}.
  \end{eqnarray*}
  If $|U| = 4$, write $U = \{x,\,a,\,b,\,c\}$, $K = U \backslash \{x\}$. For
  $u \in K$, let $P_u$ be the perfect matching on $U$ which pairs $u$ with $x$,
  and let $M_u = M_H \cup P_u$. The first lemma reduces to when the vertices of
  $U$ really do form a core, in the sense of Section \ref{sect:exist}.

  \begin{lemma}\label{lem:core4}
    If none of $M_u$, $u \in K$, is $(n-1)$-stable, then, up to relabelling,
    (\ref{eq:core}) holds (with $d=x$). In particular, $A_u \cup B_u = W$ for
    each $u \in K$.
  \end{lemma}

  \begin{proof}
    Consider $M_a$. The only miserable agents are $a$ and, if $y=a$, also $x$.
    By Lemma \ref{lem:pair},
    $x$ can't block since it is ranked last by both $b$ and $c$. So if $M_a$
    fails, nth$(a)$ must be $b$ or $c$, say $c$ without loss of generality.
    Then, by Lemma \ref{lem:pair}(iii),
    \begin{eqnarray}\label{eq:U41}
      {\hbox{nth}}(a) = c \;\; {\hbox{and}} \;\; \rho_c(a) \leq \rho_c (b) - (n-1).
    \end{eqnarray}
    Next consider $M_c$. This time, only $c$ can block and only if
    nth$(c) \in \{a,\,b\}$. If nth$(c) = a$ then Lemma \ref{lem:pair}(iii)
    would require $\rho_a (c) \leq \rho_a (b) - (n-1)$. But $\rho_a (c) = n$,
    so this says that last$(a) = b$, which is false. Thus,
    \begin{eqnarray}\label{eq:U42}
      {\hbox{nth}}(c) = b \;\; {\hbox{and}} \;\; \rho_b(c) \leq \rho_b (a) - (n-1).   \end{eqnarray}
    Finally, consider $M_b$. By the same reasoning as in the previous step, we
    can't have nth$(b) = c$, and so $M_b$ can only fail if
    \begin{eqnarray}\label{eq:U43}
      {\hbox{nth}}(b) = a \;\; {\hbox{and}} \;\; \rho_a(b) \leq \rho_a (c) - (n-1).
    \end{eqnarray}
    Now it's easy to check that (\ref{eq:U41}), (\ref{eq:U42}) and
    (\ref{eq:U43}) together force $\rho_a (b) = \rho_b (c) = \rho_c (a) = 1$,
    which establishes (\ref{eq:core}).
  \end{proof}

  In the residual setup, we already know $x$ is an isolated vertex in $H$. The
  next step reduces us to a situation where all of $U$ is isolated in $H$:

  \begin{lemma}\label{lem:isolated}
    If some $u \in K$ has a neighbour in the graph $H$, then an $(n-1)$-stable
    matching exists.
  \end{lemma}

  \begin{proof}
    Write $K = \{a,\,b,\,c\}$ so that (\ref{eq:core}) holds and suppose,
    without loss of generality, that $a$ has a neighbour $v$ in $H$. The
    relations (\ref{eq:core}) imply that $v \in W$, say $v=w$. Let $w'$ be the
    vertex matched with $w$ in $M_H$. Take
    $M'_H = (M_H \backslash \{ww'\}) \cup \{aw\}$. We have three possible
    perfect matchings of $U' = \{x,\,b,\,c,\,w'\}$. Let $P'_u$ denote that
    which matches $u \in \{b,\,c,\,w'\}$ with $x$ and $M'_u := M'_H \cup P'_u$.
    We claim that at least one of the three matchings $M'_u$ must be
    $(n-1)$-stable.
    The rest of the argument is based on Lemma \ref{lem:pair}. Recall that
    $y = {\hbox{last}}(x)$. 
    \begin{itemize}
    \item
      If last$(w') \neq x$ and $y \neq w'$, then nobody is miserable in
      $M'_{w'}$.
    \item
      Suppose last$(w') = x$ and $y \neq w'$, and consider $M'_b$. Neither
      $w'$ nor $c$ is miserable. If $x$ is miserable, it doesn't matter since
      the remaining elements of $U'$, $w'$ and $c$, both rank it last. $b$ is
      miserable, but nth$(b) = a \not\in U'$. So $M'_b$ is $(n-1)$-stable.
    \item
      Finally, suppose $y = w'$ and consider $M'_b$ again. As before, neither
      $x$ nor $b$ can block. But now $w'$ will be miserable if last$(w') = c$.
      For $w'$ to block, we require that nth$(w') \in \{x, \, b\}$ gain at
      least $n-1$ by switching to $w'$. But $x$ ranks $w'$ last, by assumption,
      so if $M'_b$ is not $(n-1)$-stable,
      the only possibility is nth$(w') = b$ and
      $\rho_b(w') \leq \rho_b (x) - (n-1) \leq n$. But $\rho_b(a) = n$, so
      $\rho_b (w') \leq n-1$. This means $b$ is happy in $M'_c$. Since we've
      already assumed last$(w') = c \neq b$, this means $c$ is the only
      miserable vertex in $M'_c$. But nth$(c) = b$, who is happy, so $M'_c$ is
      $(n-1)$-stable instead.
    \end{itemize}
  \end{proof}

  From now on, we can write $H = H[W]$, that is, the subgraph induced by $W$ is
  all of $H$. We can use the notation introduced in Stage 2. We are now ready
  to introduce the first repair family {\bf (R1)},
  which will require a detailed analysis. 
  \\
  \par Call an ordered pair $(w_1, \, w_2)$ of distinct elements of
  $W$ \emph{available} if $W \backslash \{w_1, \, w_2\}$ admits a perfect
  matching in $H$. In the notation from Stage 2, this means $w_2 \in D_H (w_1)$
  and $w_1 \in D_H (w_2)$. Note that the set of available pairs is non-empty,
  since $(w,\,\pi_H (w))$ is available, for any $w$. Given an available pair
  $(w_1, \, w_2)$, let $z$ be any element of $K$ other than last$(w_2)$. We
  define a perfect matching on $K_{2n}$ by
  \begin{eqnarray}\label{eq:R1}
    M = M_1(w_1, \, w_2; \, z) = \{xw_1, \, zw_2, \, K \backslash \{z\}, \, M^{*} \},
  \end{eqnarray}
  where $M^{*}$ is any perfect $H$-matching of $W \backslash \{w_1, \, w_2\}$.
  The family {\bf (R1)} consists of all possible $M_1(w_1, \, w_2; \, z)$.

  \begin{lemma}\label{lem:winR1}
    A matching $M_1(w_1, \, w_2; \, z)$ is $(n-1)$-stable unless one of the
    following hold:
    \par (B.i): The pair $w_1w_2$ blocks, which can only possibly
    happen when $x \not\in {\hbox{win}}(w_1|w_2)$ and
    $z \not\in {\hbox{win}}(w_2 |w_1)$.
    \par (B.ii): The pair $xw_2$ blocks, which can only possibly happen
    when $w_1 \not\in {\hbox{win}}(x|w_2)$ and $z \not\in {\hbox{win}}(w_2|x)$.
    \par (B.iii): The pair $w_1z$ blocks, which can only possibly
    happen when $x \not\in {\hbox{win}}(w_1|z)$ and
    $w_2 \not\in {\hbox{win}}(z|w_1)$.
  \end{lemma}

  \begin{proof}
    No element covered by the matching $M^{*}$ can be in a blocking pair,
    because they are all happy. Consider the two elements of
    $K \backslash \{z\}$. One ranks the other highest, so is happy. The other
    ranks it $n$:th, so would only switch to its favourite, which must be $z$.
    But it is $z$:s $n$:th and $z$ is already matched to an element of $W$,
    which it doesn't rank last, so $z$ would not switch to it. This leaves only
    the four elements $x,\,z,\,w_1,\,w_2$ which can occur in a blocking pair.
    Two pairs are already matched. Of the remainder, $xz$ cannot be a
    blocking pair because $x = {\hbox{last}}(z)$. This leaves the three pairs in
    (B.i), (B.ii), (B.iii), and the window conditions just describe what it
    means for any such pair to block, given who they are matched to already.
  \end{proof}

  First suppose some $w_1 \in W$ has $\rho_{w_1}(x) \leq n-1$. Then (B.i) and
  (B.iii) can't hold no matter what. Take $w_2 = \pi_H (w_1)$ and $z$ to be the
  top-ranked $K$-vertex of $w_2$: thus, $\rho_{w_2}(z) \leq 2n-3$. Then
  $z \not\in {\hbox{win}}(w_2|x)$ forces $\rho_{w_2}(x) \leq n-2$. So switch
  the roles of $w_1$ and $w_2$ (and of $z$). Once again only (B.ii) can
  possibly hold. But if it holds in both cases, it means
  $w_1 \not\in {\hbox{win}}(x|w_2)$ and $w_2 \not\in {\hbox{win}}(x|w_1)$.
  Since both can't happen, we must have an $(n-1)$-stable matching somewhere.
  \\
  \par So henceforth we can assume
  \begin{eqnarray}\label{eq:B2}
    \rho_w (x) \geq n, \;\;\, \forall \, w \in W.
  \end{eqnarray}
  Then (B.ii) would force $z = {\hbox{last}}(w_2)$, which is not the case. For
  (B.iii), we must have $\rho_z (w_1) \leq n-1$, as otherwise $w_2 \not\in
  {\hbox{win}}(z|w_1)$ would force last$(z) = w_2$, which is not the case
  since last$(z) = x$. But
  $z$ is isolated in $H$, by Lemma \ref{lem:isolated}, so if
  $\rho_z (w_1) \leq n-1$, then 
  $\rho_{w_1} (z) \geq n$. Then (B.iii) can only be satisfied if
  $\rho_{w_1} (z) = n$ and $x = {\hbox{last}}(w_1)$. In summary, we may
  henceforth also assume that, for every available pair $(w_1, \, w_2)$ and
  admissible $z$, 
  \begin{eqnarray}\label{eq:B23}
    {\hbox{(B.ii) doesn't hold.}} \nonumber \\
    {\hbox{If (B.iii) holds, then $\rho_{w_1}(z) = n$ and last$(w_1) = x$}}. \nonumber \\
    {\hbox{If $z \not\in \{{\hbox{nth}}(w_1), \, {\hbox{last}}(w_2)\}$, then failure of $M_1(w_1, \, w_2; \, z)$}} \Rightarrow {\hbox{(B.i) holds}}.
  \end{eqnarray}
$\;$ \par 
  For any $w_1 \neq w_2$ in $W$, denote
  $Z(w_1| w_2) = K \cap {\hbox{win}}(w_1|w_2)$.
  
  \begin{lemma}\label{lem:R1struct}
    Suppose (\ref{eq:B2}) and (\ref{eq:B23}) hold and that no member of family
    {\bf (R1)} is $(n-1)$-stable. Then
    \par (i) $D_H(w) \subseteq N_H (w)$ for every $w \in W$. Thus, Theorem
    \ref{thm:struct} applies and $D_H (w) = N_H (w)$ for every $w$, i.e: every
    arc of $H$ is an available pair. 
    \par (R11): If $w_1w_2 \in E(H)$, then
    $x \not\in {\hbox{win}}(w_1|w_2)$.
    \par (R12): If $w_1w_2 \in E(H)$, then $Z(w_2|w_1)$ can consist of
    at most one element $z$, in which case $z = {\hbox{nth}}(w_1)$ and
    $M_1(w_1, \, w_2; \, z)$ fails via (B.iii). In particular, $w_1 \in A_z$ and
    $w_2 \in B_z$.
  \end{lemma}

  \begin{remark}\label{rem:R1struct}
    Note that (R11) and (R12) also hold with the roles of $w_1, \, w_2$
    reversed, since the hypotheses are for an undirected edge. Similar remarks
    apply to, for example, Lemmas \ref{lem:R4stable} and \ref{lem:Z} below.
  \end{remark}
  
\emph{Proof of Lemma \ref{lem:R1struct}.}
    Suppose $w_1w_2$ is an unordered available pair which is not an edge
    in $H$. By definition of $H$, we can choose the ordering and relabel if
    necessary so that $\rho_{w_2}(w_1) \geq n$. Choose $z$ so as to force us
    into state (B.i), as in (\ref{eq:B23}). But now
    $z \not\in {\hbox{win}}(w_2|w_1)$ forces $z = {\hbox{last}}(w_2)$, a
    contradiction. This proves (i).

    Now let $w_1w_2 \in E(H)$. By (i), $(w_1, \, w_2)$ is an available
    (ordered) pair. By again choosing $z$ to force us into state (B.i), we
    establish (R11).

    Similarly, if $w_1w_2 \in E(H)$, then $\rho_{w_2}(w_1) \leq n-1$ so
    win$(w_2|w_1)$ can't contain last$(w_2)$. Thus, by (\ref{eq:B23}), choosing
    any $z \in Z(w_2|w_1)$ other than nth$(w_1)$ would force us into state
    (B.i). But (B.i) explicitly states that $z \not\in Z(w_2|w_1)$. This proves
    that $Z(w_2|w_1)$ can only contain $z = {\hbox{nth}}(w_1)$ and that failure
    of $M_1(w_1, \, w_2; \, z)$ forces (B.iii). Finally, the condition
    $w_2 \not\in {\hbox{win}}(z|w_1)$ then forces $w_1 \in A_z$ and
    $w_2 \in B_z$, since $z$:s first, $n$:th and last choices are all
    in $U$.  
  \qed
$\;$ \\ \par
  From now on, we are assuming every member of family {\bf (R1)} fails to be
  $(n-1)$-stable. The completion of Stage 3 now divides into two cases,
  depending on whether or not $H[W]$ contains any edges other than those in
  $M_H$. In either case, a new family of matchings will be shown to contain at
  least one which is $(n-1)$-stable. Note that Theorem \ref{thm:struct} will
  only be needed in Case 2 below. 
  \\
  \\
  {\sc Case 1:} $H[W] = M_H$.
  \\
  \par Here $M_H$ is the unique perfect matching of $H$, so $\pi_H(u)$ refers
  unambiguously to the partner of $u$ in this matching.

  \begin{lemma}\label{lem:tourney}
    Under the current assumptions, all of the following hold:
    \par (i) For each $w \in W$, the top $n-1$ agents in $w$'s ranking consist
    of $\pi_H(w)$, one vertex $z_w \in K$ and $n-3$ other vertices of $W$.
    \par (ii) If $w_1w_2 \not\in M_H$, then exactly one of the two
    ranks the other amongst its top $n-1$.
    \par (iii) Every $w \in W$ has last$(w) = x$.
    \par (iv) $z_{w} = {\hbox{nth}}(\pi_H(w))$.
    \par (v) $w \in A_{z_{\pi_H(w)}}$ and $w \in B_{z_w}$. In particular,
    $z_w \neq z_{\pi_H(w)}$.
  \end{lemma}

  \begin{proof}
    Fix a $w \in W$. By definition of $H$, $\pi_H(w)$ is among the $n-1$
    top-ranked
    agents of $w$. Since $(\pi_H(w), \, w)$ is an available pair, (R12)
    implies that
    $Z(w|\pi_H(w)) = K \cap {\hbox{win}}(w|\pi_H(w))$
    contains at most the single
    element nth$(\pi_H(w))$. But the window automatically contains $w$'s top
    $n-1$-ranked agents, so this implies there is \emph{at most} one core agent
    among them. Since $x$ is not among them, by (\ref{eq:B2}), this means at
    least $n-3$ non-neighbours of $w$ in $W$ are in its top $n-1$.

    Sum over all non-neighbour ordered pairs $(w,\,w')$ such that
    $\rho_w(w') \leq n-1$. Since $|W| = 2n-4$, the sum is at least
    $(2n-4)(n-3)$. On the other hand, by definition of $H$, every non-edge of
    $H$ can contribute at most one to the sum, so the sum is at most
    $\binom{2n-4}{2} - (n-2)$, which also equals $(2n-4)(n-3)$. It follows that
    all the bounds in the previous paragraph must hold tightly. This directly
    establishes parts (i) and (ii). It also means each $Z(\pi_H(w)| w)$ is a
    singleton set, so (R12) holds from which (iii), (iv) and (v) follow.
    \end{proof}

    Note that, in particular, part (iii) above means we are now reduced to a
    situation where every other agent, in both $W$ and $K$, ranks $x$ last. Let
    $f(u)$ denote the agent ranked first by $u$. We can now find a family of
    $(n-1)$-stable perfect matchings on $K_{2n}$ in Case 1. We first describe
    the family, then show that any member of it is $(n-1)$-stable and only in
    the last step confirm that the family is non-empty.
    \\
    \\
    {\bf (R2)} A member $M_2(r,\,\alpha,\,\gamma)$ is determined by three
    parameters. The conditions are:
    \begin{itemize}
    \item
      $r \in K$. Put $u = {\hbox{nth}}(r)$, $t = {\hbox{nth}}(u) = f(r)$.
    \item
      $\alpha \in A_{f(r)}$. Note that then $\alpha \in W$. 
    \item
      $\gamma \in W \backslash \{\alpha\}$ is such that $z_{\gamma} = r$ and one
      or other of the following two options occurs:
      \begin{itemize}
      \item
        $\gamma = \pi_H(\alpha)$. In this case,
        \begin{eqnarray}\label{eq:R21}
          M_2(r,\,\alpha,\,\gamma) = \{xu, \, t\alpha, \, r\gamma\} \cup (M_H \backslash \{\alpha \, \pi_H(\alpha)\}\}).
        \end{eqnarray}
      \item
        $\gamma \neq \pi_H(\alpha)$ but $\pi_H(\alpha)$ ranks $\pi_H(\gamma)$ among its top
        $n-1$. In this case,
        \begin{eqnarray}\label{eq:R22}
          M_2(r,\,\alpha,\,\gamma) =  \{xu, \, t\alpha, \, r\gamma, \, \pi_H(\alpha)\,\pi_H(\gamma)\} \cup (M_H \backslash \{\alpha\,\pi_H(\alpha), \, \gamma\,\pi_H(\gamma)\}).
        \end{eqnarray}
      \end{itemize}
    \end{itemize}

    \begin{lemma}\label{lem:R2stable}
      Every member of family {\bf (R2)} is $(n-1)$-stable.
    \end{lemma}

    \begin{proof}
      Fix any $M=M_2(r,\,\alpha,\,\gamma)$. By definition of $A_t$ and
      $z_{\gamma}$, both $\gamma$ and $t$ are happy, and so is $\pi_H(\alpha)$ in
      option (ii). Since we're in Case 1, Lemma \ref{lem:block} rules out every
      edge of $H$ as a blocking pair, and thus a blocking pair must contain a
      miserable vertex. But Lemma \ref{lem:tourney}(iii) implies that only $u$,
      and perhaps $x$, can be miserable. But $x$ cannot block since everyone
      would be miserable if matched to it. This leaves $u$ and, by Lemma
      \ref{lem:block} again, the only possible blocking pair is
      $\{u,\,{\hbox{nth}}(u)\} = \{u,\,t\}$. But $t$ is happy.
    \end{proof}

    To prove that the family {\bf (R2)} is non-empty, we require one further
    reduction:

    \begin{lemma}\label{lem:R2empty}
      If there exists no member of {\bf (R2)} with $\gamma = \pi_H(\alpha)$,
      then $w \in A_{f(z_w)}$ for every $w \in W$.
    \end{lemma}

    \begin{proof}
      For $w \in W$, set $\mathcal{M}(w) := \{z \in K : w \in A_z\}$. Then
      \begin{eqnarray}\label{eq:Msum}
        \sum_{w \in W} |\mathcal{M}(w)| = \sum_{z \in K} |A_z| = 3(n-2).
      \end{eqnarray}
      The $2n-4$ elements of $W$ can be divided into $n-2$ pairs
      $\{\alpha, \, \pi_H(\alpha)\}$. Take such a pair and set $p = z_{\alpha}$,
      $q=z_{\pi_H(\alpha)}$. By Lemma \ref{lem:tourney}(v),
      $q \in \mathcal{M}(\alpha), \, p \not\in \mathcal{M}(\alpha)$. Further,
      $f(q) \not\in \mathcal{M}(\alpha)$, because if it were,
      $M_2(q,\,\alpha,\,\pi_H(\alpha))$ would be a member of {\bf (R2)}.
      Symmetrically, $p \in \mathcal{M}(\pi_H(\alpha))$ whereas
      $q, \, f(p) \not\in \mathcal{M}(\pi_H(\alpha))$. But exactly one of
      $f(p) = q$, $f(q) = p$ holds, so this implies that
      \begin{eqnarray}\label{eq:Msumm}
        |\mathcal{M}(w)| + |\mathcal{M}(\pi_H(w))| \leq 3, \;\; {\hbox{for all $w \in W$}}.
      \end{eqnarray}
      Summing over the $n-2$ edges of $H$ and comparing with (\ref{eq:Msum}),
      we conclude that equality holds in (\ref{eq:Msumm}) for every $w$. Fix a
      $w$ and assume $f(q) = p$, without loss of generality. Equality in
      (\ref{eq:Msumm}) means $\mathcal{M}(w) = \{q, \, f(p)\}$ and
      $\mathcal{M}(\pi_H(w)) = \{p\}$. Unwinding this, it says that
      $w \in A_{f(z_w)}$ and $\pi_H(w) \in A_{f(z_{\pi_H(w)})}$. So this holds for every
      $w \in W$, which is what the lemma claims.
    \end{proof}

    For each $r \in K$, let $G_r = \{w \in W : z_w = r\}$. For each edge of
    $H$, the two ends lie in different $G_r$, by Lemma \ref{lem:tourney}(v).
    Since
    $n \geq 4$, $|W| = 2n-4 \geq 4 > 3 = |K|$, so some $G_r$ contains two
    non-adjacent vertices $w_1, \, w_2$. By Lemma \ref{lem:tourney}(ii),
    exactly one of $\pi_H(w_1), \, \pi_H(w_2)$ ranks the other among its top
    $n-1$: say
    $\pi_H(w_1)$ thus ranks $\pi_H(w_2)$, without loss of generality. By Lemma
    \ref{lem:R2empty}, we may assume $w_1 \in A_{f(r)}$. But then
    $M_2(r,\,w_1,\,w_2)$ is a member of {\bf (R2)} and we are done with Case 1.
    \qed
    $\;$ \\ \\
    {\sc Case 2:} $H[W] \neq M_H$.
    \\
    \par First some bookkeeping items.
    \begin{itemize}
    \item
      Call a vertex $w \in W$ \emph{rich} if deg$_H(w) \geq 2$, and \emph{poor}
      if deg$(w) = 1$. Since $H[W]$ isn't just a perfect matching, at least one
      rich vertex exists. 
\item
  Let $\lambda w$ denote the lowest-ranked $H$-neighbour of $w$ and set
  win$(w) = {\hbox{win}}(w|\lambda w)$. Say that $w_1$ \emph{tolerates} $w_2$ if
  $w_2 \in {\hbox{win}}(w_1)$. By (R11), $x$ is not tolerated by any $w \in W$.
\item
  Let $Z_w = Z(w|\lambda w)$. By (R12), this set contains at most one element,
  nth$(\lambda w)$. Put $\eta(w) = |Z_w|$, so $\eta(w) \in \{0,\,1\}$.
\end{itemize}

\begin{lemma}\label{lem:rich}
  If $w$ is rich, then $\eta(w) = 0$.
\end{lemma}

\begin{proof}
  The proof is by contradiction. Suppose $w$ is rich and $\eta(w) = 1$. Let
  $Z_w = \{z\}$ and put $v = \lambda w$. By (R12),
  $z = {\hbox{nth}}(v)$ and $v \in A_z$.
  Since Theorem \ref{thm:struct} holds, every $H$-neighbour of a rich vertex is
  also rich, so $v$ is rich. In particular, this means win$(v)$ contains at
  least $n$ elements, so $z \in {\hbox{win}}(v)$. Thus, by (R12) again, $z$ is
  the unique element of $Z_v$ and failure of
  $M_1(\lambda v, \, v; \, z)$ implies
  that $\rho_z(v) \geq \rho_z (\lambda v) + n-1$. A priori, this means
  $\rho_z(v) \geq n$, which contradicts \\ $v \in A_z$. 
  \end{proof}

  We now introduce the ``repairing'' family {\bf (R3)} of matchings for Case 2.
  As with {\bf (R2)}, we first describe the family, then sufficient conditions
  for a member to be $(n-1)$-stable and finally prove that at least one such
  member exists. Only in the final step will Theorem \ref{thm:struct} be needed
  again.
  \\
  \\
  {\bf (R3)}: A member $M = M_3(p, \, P;\, z)$ of the three-parameter family is
  defined as follows: 
  \begin{itemize}
  \item
    $p$ and $P$ lie in different components, $C_p$ and $C_P$, of $H[W]$ and
    tolerate one another.
  \item
    Set $a = \lambda p$, $c = \lambda P$. Then $z \in K \backslash \{{\hbox{last}}(c), \, {\hbox{nth}}(a) \}$.
    \item Then define
  \begin{eqnarray*}
    M_3(p, \, P;\, z) = \{xa, \, zc, \, pP, \, K \backslash \{z\}\} \cup M^{*}_p \cup M^{*}_{P} \cup M^{**},
    \end{eqnarray*}
    where $M^{*}_p$ is any perfect matching of
    $C_p \backslash \{p,\,a\}$, $M^{*}_{P}$ is any perfect matching of
    $C_P \backslash \{P,\,c\}$ and
    $M^{**}$ is any perfect matching of the remaining components of $H[W]$.
  \end{itemize}

  \begin{lemma}\label{lem:R3stable}
    The matching $M_3(p,\,P;\,z)$ is $(n-1)$-stable unless both of the following
    hold:
    \par (i) last$(a) = x$.
    \par (ii) nth$(a) \in \{c,\,P\}$ and gains at least $n-1$ by switching to
    $a$.
  \end{lemma}

  \begin{proof}
    We apply Lemma \ref{lem:block}. First suppose there is a blocking pair
    consisting of two happy vertices, i.e.: of an $H$-edge. By construction,
    the only vertices of $W$ which might be unhappy are $a,\,p,\,c,\,P$ and the
    only two $H$-edges amongst these are $ap$ and $cP$. But $p$
    tolerates $P$ and so would gain at most $n-2$ by switching to
    $a = \lambda p$. Similarly for $P$.

    Thus, Lemma \ref{lem:block} says that a blocking pair must be of the form
    $uv$, where $u$ is miserable, $v = {\hbox{nth}}(u)$ and $v$ would
    gain at least $n-1$ by switching to $u$. Neither $p$ nor $P$ is miserable,
    since they tolerate one another. No vertex of $K$ is miserable, since none
    is matched with $x$, who they all rank last. $c$ is not miserable, by
    definition of $z$. This leaves $x$ and $a$.

    Suppose $x$ is miserable, so last$(x) = a$. Everyone else in $K$ ranks $x$
    last, so won't gain by switching to it. As for elements of $W$, recall that
    (\ref{eq:B2}) is already being assumed to hold. Thus, an element $w \in W$
    could only gain $n-1$ by switching to $x$ if it is currently matched with
    last$(w)$, i.e.: if it is also miserable. But we've already ruled out
    everyone but $a$ in that case.

    So we're reduced to assuming $a$ is miserable, so (i) holds, and that
    nth$(a)$ gains at least $n-1$ by switching to $a$. It remains to show
    nth$(a) \in \{c,\,P\}$. We must rule out $p,\,z$ and the two elements of
    $K \backslash \{z\}$.
    \begin{itemize}
    \item
      Since $a = \lambda p$ and $p$ tolerates $P$, $p$ would gain at most $n-2$
      by switching to $a$.
    \item
      $z$ is not nth$(a)$ by construction.
    \item
      The two elements of $K \backslash \{z\}$ rank one another $1$ and $n$, in
      some order, so in neither case can gain $n-1$ by switching to $a$. 
    \end{itemize}
    \end{proof}

    Call a mutually tolerant pair $\{p, \, P\}$ \emph{bad} if no matching
    $M_3(p,\,P;\,z)$ or $M_3(P,\,p;\,z')$ is $(n-1)$-stable, for any admissible
    $z$ or $z'$. Call it \emph{good} otherwise.

    \begin{lemma}\label{lem:bads}
      Let $\{p,\,P\}$ be a bad pair, with $a = \lambda p$, $c = \lambda P$. Then
 \par (i) last$(a) = {\hbox{last}}(c) = x$.
 \par (ii) Either,
 \par - nth$(a) = P$ and $P$ ranks $a$ above $c$, or
 \par - nth$(c) = p$ and $p$ ranks $c$ above $a$.
    \end{lemma}

    \begin{proof}
      Lemma \ref{lem:R3stable} immediately establishes (i) and both of the
      following:
      \par - nth$(a) \in \{c,\,P\}$ and gains at least $n-1$ by switching to $a$,
      \par - nth$(c) \in \{a,\,p\}$ and gains at least $n-1$ by switching to $c$.
      \\
      Suppose nth$(a) = c$ and that $c$ gains at least $n-1$ by switching to
      $a$. Since $c$ wasn't miserable (see proof of Lemma \ref{lem:R3stable}),
      this means $\rho_c(a) \leq n-1$. So nth$(c)$ can't be $a$. This already
      establishes that either nth$(a) = P$ or nth$(c) = p$ (or both) must hold.

      Finally, suppose nth$(a) = P$ and that $P$ gains $n-1$ or more by
      switching to $a$. Thus, $\rho_P(a) \leq \rho_P (p) - (n-1)$. But
      $c = \lambda P$ and $P$ tolerates $p$, which means
      $\rho_P(p) \leq \rho_P(c) + (n-2)$. Thus $\rho_P(a) < \rho_P(c)$, as
      claimed. The case nth$(c) = p$ is handled analogously. 
    \end{proof}

    We will now complete Case 2 with a counting argument, which makes use of
    Theorem \ref{thm:struct}, to show that at least one good mutually tolerant
    pair exists.

    For each $w \in W$, let tol$(w)$ denote the number of
    $w' \in W \backslash C_w$ that $w$ tolerates, and let cross$(w)$ denote the
    total number of vertices in $W \backslash C_w$. Set
    $\delta(w) := 2{\hbox{tol}}(w) - {\hbox{cross}}(w)$ and consider
    $\sum_{w \in W} \delta(w)$. An unordered (cross) pair $w,\, w'$ of vertices
    in different $H$-components contributes $+2$ to the sum if they are mutually
    tolerant, $0$ if exactly one of them tolerates the other and $-2$
    otherwise. Hence, the number of mutually tolerant pairs is at least
    $\frac{1}{2} \sum_{w \in W} \delta(w)$. Denote this number MTP.

    Now cross$(w) = (2n-4) - |C_w|$. Of the $\rho_w (\lambda w) + n-2$ agents
    in win$(w)$, at most $|C_w| - 1$ are in $w$'s own $H$-component, exactly
    $\eta(w) \in \{0,\,1\}$ of them are in $K$, and none of them is $x$,
    by (R11). Thus,
    \begin{eqnarray*}
      \delta (w) \geq 2(\rho_w (\lambda w) + n-2 - |C_w| - \eta(w) + 1) - ((2n-4) - |C_w|) \\ = (2\rho_w (\lambda w) - |C_w|) + 2 - 2\eta(w) \\ = (2 {\hbox{deg}}_H(w) - |C_w|) + (2-2\eta(w)) + 2(\rho_w(\lambda w) - {\hbox{deg}}_H (w)).
    \end{eqnarray*}
    The first bracketed term is what we denoted $e(w)$ in Theorem
    \ref{thm:struct}, and is therefore non-negative. So is the second bracket,
    since $\eta(w) \leq 1$. Finally, so is the third bracket since it is the
    number of non-neighbours which $w$ ranks higher than $\lambda w$. Let
    $\Lambda$ denote the set of $w \in W$ which rank at least one element
    outside $C_w$ higher than $\lambda w$. Thus,
    \begin{eqnarray}\label{eq:mutual}
      {\hbox{MTP}} \geq \frac{1}{2} \sum_{w \in W} \delta(w) \geq \sum_{w \in W} (1 - \eta(w) + \mathbf{1}_{w \in \Lambda}).
    \end{eqnarray}
    If there are no bad pairs, it suffices to have MTP strictly positive. But
    this is always the case, by Lemma \ref{lem:rich}, since there is at least
    one rich vertex in Case 2.

    So we may assume there are bad pairs. Let
    \begin{eqnarray}\label{eq:Wstar}
      W^{*} = \{w \in W : {\hbox{last}}(\lambda w) = x \; {\hbox{and nth}}(\lambda w) \in W\}.
    \end{eqnarray}
    We note three things.
    \begin{itemize}
    \item
      Firstly, if $w \in W^{*}$, then $\eta(w) = 0$ since nth$(\lambda w)
      \not\in K$.
      \item
        Secondly, by Lemmas \ref{lem:R3stable} and \ref{lem:bads}, each member
        of a bad pair lies in $W^{*}$ and there is an injective map which takes
        a bad pair to one of its ends $w$ such that nth$(\lambda w)$ is the
        other end. Hence, the number of bad pairs is at most $|W^{*}|$.
      \item
        Thirdly, Lemma \ref{lem:bads} also implies that the other end in that
        case lies in $\Lambda$.
      \end{itemize}
      These three observations imply that, just restricting the sum in (\ref{eq:mutual}) to $W^{*}$ yields
      \begin{eqnarray*}
        {\hbox{MTP}} \geq |W^{*}| + |W^{*} \cap \Lambda| \geq (\# {\hbox{bad pairs}}) + 1.
      \end{eqnarray*}
      This completes Stage 3.
    \qed
    
    \subsection*{Stage 4 (the case $|U| \geq 6$)} The overall strategy is
    similar to Stage 3 and involves a chain of reductions. The first stage
    includes Lemmas \ref{lem:core61}-\ref{lem:isolated6} below, where the first
    two can together be considered analogous to Lemma \ref{lem:core4}, and the
    third analogous to Lemma \ref{lem:isolated}. We then introduce a family of
    ``repair'' matchings ({\bf R4}), which are roughly analogous to the family
    ({\bf R1}). When all members in this family fail, we introduce the final
    family {\bf (R5)}, which is roughly analogous to {\bf (R3)}: there is no
    need for an analogue to family {\bf (R2)} now, because the counting
    argument used to finish Stage 3 has more ``slack'' when $|U| \geq 6$.

    We henceforth assume all the reductions performed in Stage 1 and the
    structural results in Stage 2. All notation is inherited from previous
    stages.

    \begin{lemma}\label{lem:core61}
      If every member of the test family {\bf (T)} fails to be $(n-1)$-stable,
      then $|U| \leq n+2$ and for every $u \in O$,
      $t_u := {\hbox{nth}}(u) \in O$ and win$(t_u | u) \subseteq W \cup \{u\}$.
    \end{lemma}

    \begin{proof}
      Fix $u \in O$. Let $Q = O \backslash \{u\}$. By assumption, no
      matching of the form $M = M_H \cup \{xu\} \cup M^{*}$, where $M^{*}$
      is a perfect matching of $Q$, is $(n-1)$-stable. Since every member of
      $O$ ranks $x$ last, the only miserable agents in such a matching are $u$
      and possibly $x$. But $x$ cannot be in a blocking pair for the same
      reason, and since agents in $M_H$ are happy. Thus, by Lemma
      \ref{lem:pair}, for every such matching, $t = t_u \in Q$ and $t$ gains at
      least $n-1$ by switching to $u$. In particular, the latter means
      $\rho_t (u) \leq n$.

      Suppose win$(t|u)$ contains some $q \in Q \backslash \{t\}$. There exists
      a matching of the above type in which $t$ is paired with $q$. But in that
      case, $t$ would gain at most $n-2$ by switching to $u$. So there can be
      no such $q$, thus win$(t|u) \subseteq W \cup \{x,\,u\}$. But
      $\rho_t (u) \leq n$, so win$(t|u)$ does not contain last$(t) = x$.

      Finally, then,
      \begin{eqnarray*}
        |W \cup \{u\}| = 2n + 1 - |U| \geq |{\hbox{win}}(t|u)| \geq n-1 \;\; \Rightarrow \;\; |U| \leq n+2.
      \end{eqnarray*}
    \end{proof}

    \begin{lemma}\label{lem:core62}
      In the notation of Lemma \ref{lem:core61}, the following hold:
      \par (i) The map $t: u \mapsto t_u$ is a permutation of $O$ without
      fixed points or $2$-cycles.
      \par (ii) $t_u$ ranks $u$ first.
      \par (iii) Writing $u_q = t^{-1}(q)$, every $q \in O$ ranks $u_q$ first,
      then $n-2$ elements of $W$.
      \par (iv) $q \in O$ cannot block any perfect matching in which it is
      either (a) paired with $u_q$, or (b) paired with
      $t_q$ and $u_q$ is not paired with $x$. 
    \end{lemma}

    \begin{remark}\label{rem:core62}
      We already know $t_q = {\hbox{nth}}(q)$ and $x = {\hbox{last}}(q)$. We
      can't pin down the agents in positions $n+1$ to $2n-2$ any further.
    \end{remark}
    
    \emph{Proof of Lemma \ref{lem:core62}}. By Lemma \ref{lem:core61}, for any
    $u \in O$, win$(t_u | u) \subseteq W \cup \{u\}$. But this window must
    contain $u$, and so $u$ is the element of $U$ which $t_u$ ranks highest. So
    for any $u \neq u'$, $t_u$ ranks $u$ above $u'$, whereas $t_{u'}$ ranks
    $u'$ above $u$. This proves that the map $u \mapsto t_u$ is one-to-one.
    Furthermore, since $t_u = {\hbox{nth}}(u)$, if $t_{t_u} = u$ then
  $u = {\hbox{nth}}(t_u)$. This would mean win$(t_u | u)$ had $2n-2 > |W| + 1$
  elements, a contradiction. This proves (i).

  If $\rho_{t_u}(u) \geq 2$, then win$(t_u|u)$ contains nth$(t_u)$, which can't
  be $u$ by the previous paragraph. But this also contradicts the window being
  contained in $W \cup \{u\}$. This proves (ii), plus that win$(t_u|u)$
  contains $n-1$ agents. Since the window is contained in $W \cup \{u\}$,
  (iii) follows immediately.

  As for (iv), since $q$ ranks $u_q$ first, it certainly won't block if
  paired with it. If paired with $t_q$ then, since $t_q {\hbox{nth}}(q)$ , it
  could only form a blocking pair with its first choice $u_q$. But $q = {\hbox{nth}}(u_q)$, so $u_q$ could only gain by switching to $q$ if it had been
  paired with its last choice, which is $x$.
  \qed
$\;$ \\ \par 
Recall that $y = {\hbox{last}}(x)$.

  \begin{lemma}\label{lem:isolated6}
    If some $t \in O$ has an $H$-neighbour, or some
    $w \in W \backslash \{y\}$ has
    $\rho_w(x) \leq n-1$, then an $(n-1)$-stable matching exists.
  \end{lemma}

  Note that the first part reduces us to when $U$ is isolated from $H$, the
  analogue of Lemma \ref{lem:isolated}, while the second part reduces us to
  the analogue of (\ref{eq:B2}), but with $y$ excluded.
  \\
  \\
  \emph{Proof of Lemma \ref{lem:isolated6}.} Pick $t \in O$. By Lemma
  \ref{lem:core62}(i), there is some $u \in O$ such that $t = t_u$, $u \neq t$.
  We consider three cases.
  \\
  \\
  \emph{Case 1:} $u \neq y$. Suppose $t$ has an $H$-neighbour, $w$ say. Let
  $M'_H = (M_H \backslash \{w,\,\pi(w)\}) \cup \{t,\,w\}$ and extend this by a
  perfect matching of $U' = (U \backslash \{t\}) \cup \{\pi(w)\}$ which pairs
  $x$ with $u$ but doesn't pair $\pi(w)$ with last$(\pi(w))$, should this be in
  $U'$.  Note that this is possible since $|U'| \geq 6$. Any such matching is
  in the test family {\bf (T)} and, arguing as in the proof of Lemma
  \ref{lem:core61}, a blocking pair must contain a miserable agent. But $x$
  isn't miserable, since $u \neq y$ and $\pi(w)$ isn't miserable by design. So
  only $u$ can be miserable, and then Lemma \ref{lem:pair} forces its blocking
  partner to be nth$(u) = t$. But $t$ is happy by design.
  \\
  \\
  \emph{Case 2:} Some $w \neq y$ has $\rho_w(x) \leq n-1$. Fix such a $w$. Let
  $O_y$ be defined as
  \begin{eqnarray*}
    O_y = O \cap \left\{ \begin{array}{lr} \{{\hbox{last}}(\pi(w))\}, & {\hbox{if $y \not\in O$}}, \\ \{{\hbox{last}}(\pi(w)), \, y, \, t_y\}, & {\hbox{if $y \in O$}}. \end{array} \right.
  \end{eqnarray*}
  Note that last$(\pi(w))$ need not be in $O$.
  Pick any $v \in O \backslash O_y$,
  which is possible since $|O| \geq 5$, and let $M$ be a perfect matching of
  $K_{2n}$ given by
  \begin{eqnarray*}
    M = \{x,\,w\} \cup \{v,\,\pi(w)\} \cup (M_H \backslash \{w,\,\pi(w)\}) \cup M^{*}, 
    \end{eqnarray*}
    where $M^{*}$ is any perfect matching on $O \backslash \{v\}$
    which matches $y$ to $t_y$ if $y \in O$.
    Observe that neither $x$ nor $w$ is miserable, by the assumptions of
    Case 2, nor is $\pi(w)$ by construction.
    Hence, no agent is miserable in $M$,
    so a blocking pair would have to be an $H$-edge with two unhappy agents, by
    Lemma \ref{lem:block}. But $w$ is happy since $\rho_w(x) \leq n-1$, as is
    every other element of $W$ except possibly $\pi(w)$. But $x$ is isolated in
    $H$ (Stage 1 reductions), and $\pi(w)$ could only form a blocking pair with
    an element of $O \backslash \{t_y\}$, since $t_y$ is matched with its first
    choice $y$ if $y \in O$, and is undefined otherwise. But either
    $O \backslash \{t_y\}$ is
    isolated in $H$, or we would already have an $(n-1)$-stable matching from
    Case 1. This deals with Case 2.
    \\
    \\
    \emph{Case 3:} $t = t_y$. We can assume $\rho_w (x) \geq n$ for each
    $w \in W \backslash \{y\}$, or else we would be back in Case 2. It just
    remains to show
    $t_y$ has no $H$-neighbour. Suppose it had such a neighbour $w$ and
    construct the perfect matching $M$ as in Case 1, so that $x$ is now paired
    with $y$. The only difference from Case 1 is that $x$ is also miserable, so
    we must rule out that $v = {\hbox{nth}}(x)$ could gain at least $n-1$ by
    switching to $x$. This can't happen if $v \in O$ so by Lemma \ref{lem:pair}
    it just remains to consider $v = \pi(w)$. But $\pi(w)$ is not matched to
    last$(\pi(w))$ in $M$ and $\rho_{\pi(w)}(x) \geq n$, so it can gain at most
    $n-2$ by switching to $x$.
    \qed
$\;$ \\ \par Before introducing the family {\bf (R4)}, we record a
  simple lemma which will be used in what follows. 

  \begin{lemma}\label{lem:harmless}
    Suppose $\rho_w(x) \geq n$ for every $w \in W \backslash \{y\}$. Let $M$ be
    a perfect matching in which $x$ is matched with $y$. If no vertex of
    $W \backslash \{y\}$ is miserable, then no blocking pair contains $x$.
  \end{lemma}

  \begin{proof}
    Suppose $xz$ is a blocking pair. We can't have $z \in U$, since then
    $z$ would rank $x$ last. So $z \in W \backslash \{y\}$. But then $z$ is not
    miserable, so $r_z \leq 2n-2$. By assumption, $\rho_z(x) \geq n$, so $z$
    can't gain $n-1$ by switching to $x$.
  \end{proof}

    A member of the family {\bf (R4)} is defined by an ordered triple
  $M = M_4(w_1,\,w_2;\,q)$ where
  \begin{itemize}
    \item
    $w_1, \, w_2 \in W$ and $w_2 \in D_H (w_1)$.
  \item
    $q \in O$, $q \neq {\hbox{last}}(w_2)$.
  \item
    Set $\xi := {\hbox{nth}}(w_1)$. If last$(w_1) = x$ and $\xi \in O$, we say
    that $\xi$ is \emph{vulnerable} and also require $q \neq \xi$. Otherwise,
    there is no extra condition on $q$ here.
  \end{itemize}
  Then we define
  \begin{eqnarray*}
    M_4(w_1,\,w_2;\,q) = \{xw_1, \, qw_2\} \cup M^{*} \cup M^{**},
  \end{eqnarray*}
  where $M^{*}$ is any perfect matching of $W \backslash \{w_1,\,w_2\}$ (known
  to exist since $w_2 \in D(w_1)$), and $M^{**}$ is a perfect matching of
  $O \backslash \{q\}$ such that, if $\xi$ is vulnerable, it is matched with
  either $u_{\xi}$ or $t_{\xi}$ (it doesn't matter which as long as it isn't
  $q$). Such a pairing is said to \emph{protect} $\xi$, see
  Lemma \ref{lem:core62}(iv).

  \begin{lemma}\label{lem:R4stable}
    The matching $M_4(w_1, \, w_2;\,q)$ is $(n-1)$-stable if neither of the
    following holds:
    \par (i) $w_1w_2 \in H$, $x \not\in {\hbox{win}}(w_1|w_2)$ and $q \not\in {\hbox{win}}(w_2 | w_1)$.
    \par (ii) last$(w_1) = x$, nth$(w_1) = w_2$ and $q \not\in {\hbox{win}}(w_2 | w_1)$.
  \end{lemma}

  \begin{proof}
    We apply Lemma \ref{lem:block}. Every vertex of
    $W \backslash \{w_1, \, w_2\}$ is happy and every vertex of $O$ is isolated
    in $H$, so the only possibility for a happy blocking pair is $w_1w_2$. This
    is case (i).
    Otherwise, a blocking pair must consist of $e$ and nth$(e)$ for some
    miserable $e$. Note that $w_2$ is not miserable by definition of $q$. So
    only the matched pair $x$ and $w_1$ could possibly be miserable. If $x$ is
    miserable, it means $w_1 = y$, and $x$ can't block by
    Lemma \ref{lem:harmless}. The last remaining possibility is that
    last$(w_1) = x$ and the pair $\{w_1, \, {\hbox{nth}}(w_1)\}$ blocks. If
    nth$(w_1) = w_2$, this gives case (ii). But nth$(w_1)$ can't be any other
    element of $W$ because they are all happy, and it can't be in $O$ because
    then it is the element $\xi$ and $\xi$ can't block, by
    Lemma \ref{lem:core62}(iv).
  \end{proof}

  From now on assume no member of family {\bf (R4)} is $(n-1)$-stable. The
  next two lemmas form an analogue to Lemma \ref{lem:R1struct}.

  \begin{lemma}\label{lem:struct6}
    $D(w) \subseteq N(w)$ for every $w \in W$. Thus, Theorem \ref{thm:struct}
    applies to $H=H[W]$ and, in particular, $D(w) = N(w)$ for each $w$.
  \end{lemma}

  \begin{proof}
    Suppose $w_2 \in D(w_1)$, equivalently $w_1 \in D(w_2)$. If
    $w_1w_2$ is a non-edge in $H$, it means that, up to reordering,
    $\rho_{w_2}(w_1) \geq n$. Consider a matching $M_4(w_1,\,w_2;\,q)$.
    Since it is
    assumed not to be $(n-1)$-stable and $w_1w_2 \not\in E(H)$,
    case (ii) of Lemma \ref{lem:R4stable} must apply, that is: last$(w_1) = x$,
    nth$(w_1) = w_2$ and $q \not\in {\hbox{win}}(w_2|w_1)$. But since
    $\rho_{w_2}(w_1) \geq n$, this forces $q = {\hbox{last}}(w_2)$, which is
    excluded by definition of {\bf (R4)}.
  \end{proof}

  For $w_1, \, w_2 \in W$, let $Z(w_1|w_2) = O \cap {\hbox{win}}(w_1|w_2)$.
  This is a direct analogue of the definition in Stage 3, where $O = K$.

  \begin{lemma}\label{lem:Z}
    Let $w_1w_2$ be an edge of $H$. Then
    \par (a) $x \not\in {\hbox{win}}(w_1|w_2)$.
    \par (b) $Z(w_1|w_2)$ contains at most one element. If so, that element is
    nth$(w_2)$ and last$(w_2) = x$.
  \end{lemma}

  \begin{proof}
    By Lemma \ref{lem:struct6}, each ordered pair $w_1w_2$ and $w_2 w_1$ is
    available to construct members of {\bf (R4)}. Since they all fail, either
    case (i) or case (ii) of Lemma \ref{lem:R4stable} must always apply. But
    case (ii) can never apply, since it requires one of the $w_i$ to rank the
    other $n$:th, which can't happen since they form an $H$-edge. So case (i)
    of that lemma always applies, which already establishes part (a) of this
    one. Moreover, we have failure for every possible $q$, which means no
    admissible $q$ lies in win$(w_1|w_2)$. This leaves last$(w_1)$ and the
    element denoted $\xi$ as possible elements of $Z(w_1|w_2)$, so it just
    remains to rule out the former. But this also follows from
    $w_1w_2$ being an $H$-edge: it means $\rho_{w_1}(w_2) \leq n-1$
    and so win$(w_1|w_2)$ contains at most $2n-3$ elements.
  \end{proof}

  We are now ready to introduce the final repair family {\bf (R5)}, which is a
  close analogue of the family {\bf (R3)} from Stage 3. As then, for each
  $w \in W$ we let $\lambda w$ denote the lowest ranked $H$-neighbour of $w$
  and set win$(w) = {\hbox{win}}(w|\lambda w)$. We say that $w_1$ tolerates
  $w_2$ if $w_2 \in {\hbox{win}}(w_1)$. We say $w_1$ and $w_2$ form a
  \emph{cross pair} if they lie in different components of $H=H[W]$.

  Lemma \ref{lem:Z}(a) applied to the ordered pair
  $(w,\,\lambda w)$ implies that
  $x \not\in {\hbox{win}}(w)$ and thus
  ${\hbox{win}}(w) \cap U = {\hbox{win}}(w) \cap O = Z(w|\lambda w)$. Let
  $\eta(w) := |{\hbox{win}}(w) \cap U|$. Thus, $\eta(w) \in \{0,\,1\}$ and
  $\eta(w) = 1$
  if and only if last$(\lambda w) = x$ and
  nth$(\lambda w) \in {\hbox{win}}(w) \cap O$.

  A member of family {\bf (R5)} depends on three parameters,
  $M = M_5(p,\,P;\,q)$, where
  \begin{itemize}
  \item
    $p$ and $P$ are a mutually tolerant cross pair.
  \item
    Put $a = \lambda p$, $c = \lambda P$. Then $q \in O$ and
    $q \neq {\hbox{last}}(c)$.
  \item
    Moreover, if last$(a) = x$ and $\xi := {\hbox{nth}}(a) \in O$, then
    $q \neq \xi$. Such an $\xi$ is called vulnerable. 
  \end{itemize}
  Then we define
  \begin{eqnarray*}
    M_5(p,\,P;\,q) = \{xa, \, qc, \, pP\} \cup M^{*} \cup M^{**},
  \end{eqnarray*}
  where $M^{*}$ is any perfect $H$-matching of $W \backslash \{a,\,c,\,p,\,P\}$
  (guaranteed to exist by Theorem \ref{thm:struct}), and $M^{**}$ is a perfect
  matching of $O \backslash \{q\}$ such that, if $\xi$ is vulnerable, then it
  is matched to either $u_{\xi}$ or $t_{\xi}$. As with {\bf (R4)}, we say that
  such a matching protects $\xi$, since it means $\xi$ can't be in any blocking
  pair, by Lemma \ref{lem:core62}(iv).

  We now prove analogues of Lemmas \ref{lem:R3stable} and \ref{lem:bads}.

  \begin{lemma}\label{lem:R5stable}
    The matching $M_5(p,\,P;\,q)$ is $(n-1)$-stable unless last$(a) = x$,
    nth$(a) \in \{c,\,P\}$ and that vertex gains at least $n-1$ by switching to
    $a$.
  \end{lemma}

  \begin{proof}
    We apply Lemma \ref{lem:block}. There are no blocking $H$-edges, for the
    same reason as in the proof of Lemma \ref{lem:R3stable}. No element of $O$
    is miserable (none is matched to $x$), and the unhappy elements of $W$ are
    among $a,\,c,\,p,\,P$. But $p$ and $P$ aren't miserable, because they are
    mutually tolerant, and $c$ isn't miserable by definition of $q$. This
    leaves $x$ and $a$, and now $x$ doesn't matter by Lemma \ref{lem:harmless}.
    If $a$ is miserable, then last$(a) = x$ and it must block together with
    nth$(a)$. If nth$(a) \in W$, then it must be one of $c$ and $P$, for the
    same reasons as in Lemma \ref{lem:R3stable}. If nth$(a) \in O$, then it is
    the element $\xi$, which is protected.
  \end{proof}

  A mutually tolerant pair $p, \, P$ is said to be \emph{bad} if both
  $M_5(p,\,P;\,q)$ and $M_5(P,\,p;\,q)$ fail to be $(n-1)$-stable for all
  admissible $q$.

  \begin{lemma}\label{lem:R5bads}
    If a mutually tolerant cross pair $p, \, P$ is bad, then
    last$(a) = {\hbox{last}}(c) = x$ and either nth$(a) = P$ or nth$(c) = p$.
  \end{lemma}

  \begin{proof}
    This is proven in exactly the same way as Lemma \ref{lem:bads}.
  \end{proof}
  
  We now compute as at the end of Stage 3. Put $|U| = 2s$. Since now
  $s \geq 3$ and $|W| = 2n-2s$,
  we can ignore the term involving $\Lambda$ from before and just
  calculate that
  \begin{eqnarray*}
    {\hbox{MTP}} \geq \frac{1}{2} \sum_{w \in W} \delta(w) \geq \sum_{w \in W} (s-1-\eta(w)) \geq |W| + |W^{*}|.
  \end{eqnarray*}
  As before, $|W^{*}|$ is an upper bound for the number of bad pairs. But
  $|U| \leq n+2$, by Lemma \ref{lem:core61}, and so $|W| \geq n-2 > 0$. This
  completes the proof of Theorem \ref{thm:A}.  

  \vspace{3mm}

\section{{\bf Hardness of the decision problem}}\label{sect:decision}

We adopt a standard 2-part strategy for demonstrating NP-completeness of a new
decision problem:
\\
\\
{\sc Part 1:} Identify a so-called \emph{source problem}, i.e.: a decision
problem which is already in the literature and is known to be NP-complete.
\\
{\sc Part 2:} Describe a polynomial-time reduction of the source problem to the
problem at hand.
\\
\par The candidate we identified for Part 1 is well-known: weak stability for
stable roommates with ties, which we denote SRT. We have an even number of
agents and each agent's ranking of all others permits ties. A perfect matching
is called \emph{weakly stable} if there is no unmatched pair, both of whom
would strictly prefer one another over their assigned partners. The following
is well-known:

\begin{theorem}\label{thm:SRT}
  Deciding whether an SRT instance on $K_{2n}$ has a weakly stable matching is
  NP-complete. This is true even for instances in which every tie has length
  $2$.
\end{theorem}

The first statement was proven in \cite{R} and again in \cite{IM} with a
simpler argument. The second statement is remarked in \cite{IM}, after
Corollary 6.3.

It is this second statement we will apply because we will need it to cover
values of $t$ all the way down to $t = 2$. We will denote by 2SRT stable
roommates with ties of length at most 2.

Recall from Section \ref{sect:intro} that $t$-stability is a special case of
weak stability for roommates with partially ordered preferences. It is
\emph{not} a special case of weak stability for roommates with ties, though the
two notions are obviously not a million miles apart. Thus Part 2 of the general
strategy is non-trivial, but our reduction, described in Construction I below,
applies the idea of adding ``filler agents'' to go from an SRT instance to
an instance of $t$-stability. A similar idea appears, for example, in
\cite{CSS}, Theorem 5.3. There is a catch, however. In order for this
reduction to be polynomial-time computable, we require an \emph{upper} bound on
$t=t(n)$ of the form $t(n) \leq n^{1-\varepsilon}$, for some fixed
$\varepsilon > 0$. This is well below the upper bound given in
Theorem \ref{thm:B}.

In order to close this gap, we identified a second source problem and
construction, Construction II below, which reduces the source to $t$-stability
in polynomial time at the upper end of the range of Theorem \ref{thm:B}. Here
the source problem is also concerned with stable roommates with ties, but with
the key extra requirement that preference lists are short: each agent finds
only a bounded number of others acceptable as partners, ranking
of these permits ties and any of them is strictly
preferred to being single. In this context, a not-necessarily perfect matching
is weakly
stable if there is no unmatched, mutually acceptable pair, each of whom
is either single or matched to someone who is acceptable to them but
ranked strictly lower. 
Having full preference lists is the key reason why the
source given by Theorem \ref{thm:SRT} does not work for
$t(n) = \Omega( n^{1-\varepsilon})$. The source problem we identify to deal with
large $t$ appears to be novel. In it, acceptability is symmetric but
divided into two levels, and this division may not be symmetric.
There are other decision problems already in the
literature involving roommates with short lists, but we could find none which
would have sufficed to get us beyond
$t(n) = \left( \frac{2}{3} - \varepsilon \right)n$: see the remarks following
Theorem \ref{thm:CIM} below.
Hence, the NP-completeness of this source problem may be of
interest in its own right. 
\\
\par We will now prove Theorem \ref{thm:B} in several steps.
\\
\\
{\sc Step 1:} We present Construction I, which reduces 2SRT to $t$-stability.
\\
{\sc Step 2:} We prove Theorem \ref{thm:B} for
$2 \leq t(n) \leq n^{1-\varepsilon}$, where $\varepsilon > 0$ is any constant.
Strictly speaking, this is not needed as a separate step, since we can present
the division into ``small'' and ``large'' $t(n)$ in Step 5. We give Step 2 so
the reader can see more clearly why Construction I hits a wall at
$n^{1-\Omega(1)}$.  
\\
{\sc Step 3:} We describe a new kind of stable roommates problem with short
lists, which we \\ denote 2L-SRTI, and show via a suitable reduction from 3-SAT
that it is NP-complete.
\\
{\sc Step 4:} We present Construction II, which reduces 2L-SRTI to
$t$-stability.
\\
{\sc Step 5:} We complete the proof of Theorem \ref{thm:B} by showing that the
latter reduction works in polynomial time for the range of $t(n)$ not covered
in Step 2.

\subsection*{Construction I} Let $m, \, t \geq 2$ be integers. Let $I$ be an
instance of roommates on $K_{2m}$, with ties of length 2 permitted in ranking
lists. The $2m$ agents of this instance will be termed \emph{real} agents. Let
$R$ denote the set of real agents.

Now choose an integer $K$ satisfying
\begin{eqnarray}\label{eq:KI}
  K \geq \max \{t,\, (t-1)(m-1)\} \;\; \Leftrightarrow \;\; K \geq \left\{ \begin{array}{lr} (t-1)(m-1), & {\hbox{if $m \geq 3$}}, \\ t, & {\hbox{if $m=2$}}. \end{array} \right.
\end{eqnarray}
We pad the set $R$ with $2K$ \emph{filler} agents, which we identify with the
elements of $\mathbb{Z}_{2K}$. For a filler agent $x \in \mathbb{Z}_{2K}$, the
element $x \oplus K$ is called its \emph{favourite}, and the elements
$x\oplus 1, \, \dots, \, x \oplus (t-1)$ are called its \emph{neighbours}. Note
that (\ref{eq:KI}) implies that no neighbour of $x$ is its favourite. This idea
is obviously reminiscent of that in Step 4 from Section \ref{sect:exist},
though not exactly the same since $K$ could be much larger than $t$. Let $F$
denote the set of filler agents.

Preference lists for elements of $R \cup F$ are defined as follows:
\\
\\
\emph{Filler agents:} A filler agent $x$ ranks
\begin{itemize}
\item
  Its favourite $x\oplus K$ first
\item
  Then the remaining fillers as
\begin{eqnarray*}
  x\oplus 1, \, \dots, \, x\oplus (K-1), \, x \oplus (K+1), \, \dots, \, x\oplus (2K-1).
\end{eqnarray*}
Actually, all that matters for the construction to work is that the $t-1$
neighbours of $x$ come first (after the favourite), in any order, and then all
remaining fillers, also in any order.
\item
  The $2m$ real agents last, in any order.
\end{itemize}

\emph{Real agents:} For a real agent $a$, divide the remaining $2m-1$ agents
into groups $G^{a}_{1},\,\dots,\,G^{a}_{k}$, where $a$ ranks all those in
$G^{a}_{i}$ above all those in $G^{a}_{i+1}$, and those inside the same
$G^{a}_{i}$ are tied in its ranking. Thus, $|G^{a}_{i}| \leq 2$ for each $i$,
and so $\frac{2m-1}{2} < k \leq 2m-1$. Now $a$:s ranking is as follows:
\begin{itemize}
\item
  First, the members of $G^{a}_{1}$, in any order
\item
  Then, any $t-1$ filler agents
\item
  Then the members of $G^{a}_{2}$, in any order
\item
  Then $t-1$ more fillers, and so on through to $G^{a}_{k}$, followed by all
  remaining fillers, in any order.
\end{itemize}

The set $R \cup F$, together with the above preference lists, gives us an
instance $J$ of roommates, without ties, on $K_{2(m+K)}$.
\\
\\
{\sc Claim.} \emph{$I$ has a weakly stable matching if and only if $J$ has a
  $t$-stable matching.}
\\
\par To prove this, we need three lemmas, though the first two are really
almost trivial observations. Below, $\rho_u (v)$ denotes the position of $v$ in
$u$:s ranking with respect to $J$. Thus every
$\rho_{u}(v) \in \{1,\,\dots,\,2(m+K)-1\}$. 

\begin{lemma}\label{lem:1a}
  Let $a,\,b,\,c$ be distinct real agents.
  \par (a) If $a$ strictly prefers $b$ to $c$ in I, then
  $\rho_a (c) - \rho_a (b) \geq t$.
  \par (b) Otherwise, $\rho_a (c) - \rho_a (b) \leq 1 < t$.
\end{lemma}

\begin{proof}
  If $a$ strictly prefers $b$ to $c$, then $b$ and $c$ belong to $G^{a}_i$ and
  $G^{a}_j$ respectively,
  for some $ i < j$. In $J$ therefore, $b$ and $c$ are separated by
  at least $t-1$ fillers in $a$:s ranking, which means
  $\rho_a(c) - \rho_a(b) \geq t$.

  Otherwise, if $b$ and $c$ belong to the same $G^{a}_i$, then
  $\rho_a(c) - \rho_a (b) \leq |G^{a}_i| - 1 \leq 1 < t$. If $a$ prefers
  $c$ to $b$, then the difference is negative.
\end{proof}

\begin{lemma}\label{lem:1b}
  If $x$ and $y$ are fillers which are not mutual favourites, then neither are
  they mutual neighbours. Hence, either $\rho_x (y) = \rho_y (x) = 1$ or
  $\max \{\rho_x (y), \, \rho_y (x)\} > t$. 
\end{lemma}

\begin{proof}
  This is immediate from the definition of the filler rankings, and the fact
  that $K \geq t$.
\end{proof}

\begin{lemma}\label{lem:1c}
  In a $t$-stable perfect matching of $J$, no real agent is matched to a filler.
\end{lemma}

\begin{proof}
  Let $M$ be a $t$-stable matching of $J$, and as usual let $\pi(u)$ denote the
  partner of agent $u$ and $r_u := \rho_u(\pi(u))$. We divide $F$ into four
  subsets:
  \begin{itemize}
  \item
    $F_1 = \{x \in F: \pi(x) \in R\}$.
  \item
    $F_2 = \{x \in F: \pi(x) = x\oplus K\}$, so $F_2$ consists of the fillers
    that are matched with their favourites.
  \item
    $F_3 = \{x \in F: 1 < \rho_x(\pi(x)) \leq t\}$, so $F_3$ consists of the
    fillers that are matched with a neighbour.
  \item
    $F_4 = \{x \in F: t+1 \leq \rho_x(\pi(x)) \leq 2K-1\}$, so $F_4 = F \backslash (F_1 \cup F_2 \cup F_3)$.
  \end{itemize}
  Our goal is to show that $F_1 = \emptyset$,
  and the idea is similar to that in
  Step 4 from Section \ref{sect:exist}. Note that the sets $F_i$,
  $i = 1,\,2,\,3,\,4$, are obviously pairwise disjoint.

  First suppose $x \in F_1 \cup F_4$. Then $r_x \geq t+1$. By definition,
  $x\oplus K \not\in F_2$. If we had $x\oplus K \in F_1 \cup F_4$, then we
  would also have $r_{x\oplus K} \geq t+1$. But then the pair
  $\{x,\,x\oplus K\}$ would block with strength at least $t$. Thus $x\oplus K$
  must belong to $F_3$. Since the favourite map $x \mapsto x\oplus K$ is an
  involution, we deduce that
  \begin{eqnarray}\label{eq:1a}
    |F_1 \cup F_4| \leq |F_3| \;\; \Rightarrow \;\; |F_1| + |F_4| \leq |F_3|.
  \end{eqnarray}
  But Lemma \ref{lem:1b} immediately implies that, if $x \in F_3$, then
  $\pi(x) \in F_4$. In particular, $|F_3| \leq |F_4|$. Substituting this into
  (\ref{eq:1a}) forces $|F_1| = 0$, as desired.
  \end{proof}

  We can now prove the claim above.
  \\
  \\
  ($\Leftarrow$) Let $M$ be a $t$-stable perfect matching of $J$. By Lemma
  \ref{lem:1c}, the restriction of $M$ to the real agents is a perfect matching
  on $R$. Suppose this matching were not weakly stable, hence that there
  existed an unmatched pair $a, \, b$ of real agents both of whom strictly
  prefer one another to their respective matches $\pi(a), \, \pi(b)$. By Lemma
  \ref{lem:1a}, this pair would block $M$ with strength at least $t$, a
  contradiction.
  \\
  \\
  ($\Rightarrow$) Let $M_R$ be a weakly stable matching of the instance $I$,
  and let $M = M_R \cup \{\{x, \, x\oplus K\} : x \in \mathbb{Z}_{2K}, \, 0 \leq x < K\}$. Then $M$ is a perfect matching of $J$. Clearly, no filler can be a
  member of a blocking pair, of any strength, since each is matched with its
  favourite.

  So suppose a pair $a,\,b$ of real agents blocks $M$ with strength at least
  $t$. Then Lemma \ref{lem:1a}(b) implies that each of $a$ and $b$ must
  strictly prefer one another to their respective matches in $M_R$. But this
  would contradict weak stability of $M_R$.

  \subsection*{Proof of Theorem \ref{thm:B} for $2 \leq t(n) \leq n^{1-\varepsilon}$} Fix $\varepsilon > 0$. Let $n_0$ be as in the statement of Theorem
  \ref{thm:B}, and let $t(n)$ be a polynomial-time computable function such
  that $2 \leq t(n) \leq n^{1-\varepsilon}$ for all $n \geq n_0$. For each
  integer $m \geq 2$, let $N = N(m)$ be the least even integer satisfying 
  \begin{eqnarray}\label{eq:nI}
    N \geq \max \{2n_0, \, 2m^{1/\varepsilon}\}.
  \end{eqnarray}
  Note that, for fixed $\varepsilon$, $N(m)$ is polynomial in $m$, hence
  $t=t\left(\frac{N(m)}{2}\right)$ can be computed in polynomial time, with
  respect to $m$. Set $K = \frac{N}{2} - m$. We have
  \begin{eqnarray*}
    tm \leq \left(\frac{N}{2}\right)^{1-\varepsilon} \cdot \left(\frac{N}{2} \right)^{\varepsilon} = \frac{N}{2},
  \end{eqnarray*}
  and thus
  \begin{eqnarray*}
    K \geq tm-m = (t-1)m \geq \max\{t,\,(t-1)(m-1)\}, \;\; {\hbox{since $m, \, t \geq 2$}}.
  \end{eqnarray*}
  Thus (\ref{eq:KI}) holds and Construction I associates an instance $I$ of
  2SRT on $2m$ agents to one of $t$-stability on $2m+2K = N$ agents. Since $N$
  is polynomial in $m$, this proves NP-completeness of $t$-stability in the
  desired range.

  \subsection*{The source problem for large $t$} We consider roommates where
  preference lists are allowed to be incomplete and include ties. Specifically,
  we consider only instances where, for each agent $p$,
  \begin{itemize}
  \item
    the acceptable partners for $p$ comprise at most two groups, $A(p)$ and
    $B(p)$, such that agents within a group are tied and all agents in $A(p)$
    are preferred over all those in $B(p)$.
  \item
    $|A(p)| + |B(p)| \leq 5$ and $\max\{|A(p)|, \, |B(p)|\} \leq 4$. It is
    permitted for $B(p)$ to be empty, but not $A(p)$.
  \item
    Acceptability is a symmetric relation, but membership in $A(\cdot)$ or
    $B(\cdot)$ need not be.
  \end{itemize}
  We denote by 2L-SRTI{\footnote{SRT with incomplete lists (I) that have at most two levels (2L).}} the stable roommates problem on an arbitrary
  (possibly odd) number of agents
  with preference lists satisfying the above conditions.

  \begin{theorem}\label{thm:2L}
    The decision problem for whether or not an instance of 2L-SRTI has a weakly
    stable matching is NP-complete.
  \end{theorem}

  The proof is a three-step reduction from 3-SAT. The first two steps are
  standard and reduce to a subclass of 3-SAT formulas. The third step,
  which establishes the relation to 2L-SRTI, appears to be a novel
  construction, though involving ideas similar to ones already in the
  complexity literature.
  \\
  \\
  \emph{Step 1:} We restrict 3-SAT to formulas in which every clause has three
  literals. This is well-known to be NP-complete, e.g.: problem LO2 in
  \cite{GJ}.
  \\
  \emph{Step 2:} We apply what is known as Tovey's transformation \cite{T} to
  such 3-SAT formulas. If a variable $v$ occurs a total of $k$ times in a
  formula, then
  \begin{itemize}
  \item
    Replace it with distinct variables $v_1,\,\dots,\,v_k$, one for each
    occurrence.
  \item
    Add the $k$ clauses $(v_i \vee \lnot v_{i\oplus 1})$, where $\oplus$ denotes
    addition modulo $k$.
  \end{itemize}
  Doing this for each variable $v$ yields a 3-SAT formula in which every clause
  has size 2 or 3, and every literal appears at most twice in the entire
  formula. Hence, the decision problem for such formulas is also NP-complete.
  \\
  \\
  \emph{Step 3:} Let $\varphi$ be a 3-SAT formula in which every clause has
  size 2 or 3, and every literal occurs at most twice. We construct an instance
  of 2L-SRTI using three types of so-called \emph{gadgets}. Variable and clause
  gadgets already appear in the stable matching literature,
  e.g.: \cite{BMM, CIM}. We could find no prior mention of port gadgets in
  that context. 
  \\
  \\
  \emph{Variable gadgets:} To each variable $v$ that appears in $\varphi$, we
  associate four vertices $w_0, \, w_1, \, w_2, \, w_3$. Indices are read
  modulo $4$, so we call this a $4$-cycle. For each $i \in \mathbb{Z}_4$, we
  put $w_{i\oplus 1} \in A(w_i)$ and $w_{i \ominus 1} \in B(w_i)$. Now we know
  that each of the literals $v$ and $\lnot v$ appear at most twice in
  $\varphi$.
  Hence each occurrence of a literal can also be tagged with a unique element
  of the $4$-cycle. We tag occurrences of $v$ with $w_0$ and $w_2$, the
  so-called \emph{positive} cycle elements, and those of $\lnot v$ with $w_1$
  and $w_3$, the \emph{negative} cycle elements.
  \\
  \\
  \emph{Port gadgets:} Let $o$ denote any occurrence of a literal in
  $\varphi$, and $w$ its tagged cycle element. The port gadget of $o$
  consists of six agents denoted $a,\,b,\,c,\,x,\,y,\,z$. We place $a \in A(w)$
  and otherwise define the preference lists of these agents as in
  Table \ref{tab:port}. The set
  $P_{\mathcal{C}(o)}$ denotes the set of \emph{pool agents} of
  $o$'s clause, which has yet to be defined -- see the next step. 

  \begin{table}[ht!]
    \begin{center}
      \begin{tabular}{|c|c|c|} \hline
        ${\hbox{Agent $p$}}$ & $A(p)$ & $B(p)$ \\ \hline \hline
        $a$ & $w, \, b$ & $x$ \\ \hline
        $b$ & $a,\,c$ & ${\hbox{empty}}$ \\ \hline
        $c$ & $b$ & ${\hbox{empty}}$ \\ \hline
        $x$ & $y,\,a,\,P_{\mathcal{C}(o)}$ & $z$ \\ \hline
        $y$ & $z$ & $x$ \\ \hline
        $z$ & $x$ & $y$ \\ \hline
      \end{tabular}
    \end{center}
    \caption{Preference lists of the port agents.}\label{tab:port}
    \end{table}
$\;$ \\
    \emph{Clause gadgets:} Let $\mathcal{C}$ be a clause in $\varphi$ with $k$
    literals, where $k \in \{2,\,3\}$. To each literal
    $o \in \mathcal{C}$ we assign a port gadget as above. We also add a
    set $P_{\mathcal{C}}$ of $k-1$ \emph{pool agents}. For each
    $d \in P_{\mathcal{C}}$, the $x$-agent of each of $\mathcal{C}$:s port
    gadgets is added to $A(d)$. We leave $B(d)$ empty.    
\\
\par It is readily checked that this construction associates to the formula
$\varphi$ an instance of 2L-SRTI. Note, in particular, that for every clause
$\mathcal{C}$, $|P_{\mathcal{C}}| = k-1 \leq 2$. This guarantees that, for every
$x$-agent in a port gadget, $|A(x) \cup B(x)| \leq 5$ and $|A(x)| \leq 4$. To
prove Theorem \ref{thm:2L} we need a lemma:

\begin{lemma}\label{lem:2L}
  Let $I$ be an instance of 2L-SRTI constructed from a 3-SAT formula $\varphi$ as above. Let $\mu$ be a weakly stable matching of $I$. Then, in every port,
  \par (i) $x$ is matched to $a$ or to a pool agent of its clause;
  \par (ii) $y$ is matched to $z$.
\end{lemma}

\begin{proof}
  Suppose (i) doesn't hold. Then, according to Table \ref{tab:port}, $x$ would
  have to either be unmatched or matched to one of $y, \, z$. Also $y$ can only
  be matched to $x$ or $z$. If both $x$ and $y$ were unmatched, then
  $xy$ would block $\mu$ (for weak stability). Thus at least one pair
  among $x,\,y,\,z$ must be matched.
  \begin{itemize}
  \item
    If $xy \in \mu$, then the unmatched pair $yz$ blocks $\mu$.
  \item
    If $xz \in \mu$, then the unmatched pair $xy$ blocks $\mu$.
  \item
    If $yz \in \mu$ and $x$ were unmatched, then $xz$ would block $\mu$. 
  \end{itemize}
  Thus, (i) must hold. If $yz \not\in \mu$ then, since $x$ is matched,
  neither $y$ nor $z$ can be matched at all in $\mu$. But then they would form
  a blocking pair, contradiction. 
  \end{proof}

  \emph{Proof of Theorem \ref{thm:2L}.} Given a formula $\varphi$,
  let $I$ be the
  instance of 2L-SRTI constructed from it as above. We must show that $I$ has a
  weakly stable matching if and only if $\varphi$ is satisfiable.
  \\
  \\
  ($\Rightarrow$) Let $\mu$ be a weakly stable matching of $I$. For each
  variable $v$ of $\varphi$,
  set $v = {\hbox{true}}$ if and only if some positive
  $w_i$ in the $4$-cycle of $v$ is matched in $\mu$ with $w_{i\oplus 1}$. We
  claim that $\varphi$ is satisfied, that is,
  every clause of $\varphi$ has at least
  one true literal. Note that the indices $i$ for which
  $w_iw_{i\oplus 1} \in \mu$ must all have the same parity. Hence, since
  $v$ is tagged with a positive vertex and $\lnot v$ with a negative one,
  $\varphi$ will be satisfied as soon as any $w_i$, $i \in \mathbb{Z}_4$, is
  matched with $w_{i\oplus 1}$. 

  By Lemma \ref{lem:2L} and since for each clause the number of pool agents is
  one less than the number of literals, each clause must have at least one port
  with $xa \in \mu$. Choose such a port. Let $w$ be the corresponding
  cycle agent, in position $i \; ({\hbox{mod $4$}})$, say, in its cycle. Since
  $w_i = w \in A(a)$ and $a \in A(w)$, the pair $wa$ would block $\mu$
  unless $w_i$ is matched to $w_{i\oplus 1}$.
  \\
  \\
  ($\Leftarrow$) Fix an assignment of truth values to the variables of
  $\varphi$ so that it is satisfied. We define a matching $\mu$ on $I$ as
  follows:
  \begin{itemize}
  \item
    (A): If a variable $v$ is true, put $w_0w_1, \, w_2w_3 \in \mu$ for the
    corresponding cycle agents. Otherwise, put $w_1w_2, \, w_3w_0 \in \mu$.
  \item
    (B): For each clause $\mathcal{C}$, choose one port whose literal is true.
    Call this port \emph{needy}. In the needy port, put
    $ax, \, bc, \, yz \in \mu$. In every other port, leave
    $c$ unmatched and put $ab, \, yz \in \mu$. Finally, match the
    $x$-agents in the non-needy ports with the pool agents for $\mathcal{C}$,
    in any order.
  \end{itemize}

  Call an agent $p$ \emph{happy} if it is matched with a member of $A(p)$, and
  \emph{unhappy} otherwise. Any pair that blocks weak stability must consist of
  two unhappy agents. The rules (A) and (B) guarantee that the following agents
  are happy:
  \begin{itemize}
  \item
    Two of the four agents in each cycle, both of the same parity. Each such
    happy $w_i$ is matched to $w_{i\oplus 1}$. 
  \item
    All $x$-agents: an $x$-agent in a needy port ``needs'' to be matched to $a$
    to be happy, because all the pool agents are used up.
  \item
    All $y$- and $b$-agents.
  \item
    All pool agents.
  \item
    All $a$-agents in non-needy ports.
  \end{itemize}

  Hence, the unhappy agents are of four types:
  \begin{itemize}
  \item
    Cycle agents $w_i$ that are matched to $w_{i\ominus 1}$. Rule (A) implies
    that such agents, if tagged, are tagged to a false literal. 
  \item
    $a$-agents in needy ports.
  \item
    $c$-agents in non-needy ports.
  \item
    $z$-agents in all ports.
  \end{itemize}

  Now an unmatched $c$ would, according to Table \ref{tab:port}, only accept
  the $b$-agent in its port. But $b$ is already happy, so no $c$ can be a
  member of a blocking pair.

  Similarly, every $z$ is matched to the $y$ in its port, and to be happy it
  would have to match with $x$, which is already happy.

  Finally, consider an unhappy $w_i$. To be happy, it would have to match with
  either $w_{i\oplus 1}$ or the $a$ in its port, if it has one. But
  $w_{i\oplus 1}$ has the opposite parity to $w_i$ and so is happy. Secondly, if
  $w_i$ does have a port, then since it is tagged to a false literal, the
  corresponding $a$ cannot be needy and thus is happy. So no unhappy $w_i$ can
  be a member of a blocking pair either.

  This means any blocking pair would have to consist of two $a$ agents from the
  needy ports of two different clauses, which is impossible because they are
  not on one another's lists at all.
  \qed
  
  \subsection*{Construction II} Let $m$ be any positive integer and let $I$ be
  an instance of 2L-SRTI on $m$ agents. We assume $t, \, K$ are positive
  integers satisfying
  \begin{eqnarray}\label{eq:KII}
    t \geq \max \{4,\,m\}, \;\;\;\;\;\; K \geq t+1.
  \end{eqnarray}
  We construct an instance $J$ of roommates on $2m+2K$ agents, i.e.:
  complete preference lists and no ties. The set of agents has the form
  $R \cup F \cup \Sigma$, where
  \begin{itemize}
  \item
    $R$ is, as in Construction I, the set of \emph{real} agents in the
    instance $I$. Thus $|R| = m$.
  \item
    $F$ is, as in Construction I, the set of \emph{filler} agents indexed by
    elements of $\mathbb{Z}_{2K}$. Thus $|F| = 2K$.
  \item
    The new set $\Sigma$ consists of so-called \emph{slots}, one for each real
    agent. Thus, $|\Sigma| = m$ and we denote $\Sigma = \{\sigma_a : a \in R\}$.
  \end{itemize}

  The rankings for the different categories of agents are as follows:
  \\
  \\
  \emph{Filler agents:} The rule is exactly as in Construction I. The other
  $2K-1$ filler agents are ranked highest, in the same internal order as
  before. The remaining $2m$ agents (reals and slots) are then ranked last, in
  any order.
  \\
  \\
  \emph{Real agents:} For a real agent $a$, define the groups $G^{a}_i$ as
  before. Since $I$ is an instance of 2L-SRTI, there are at most two groups,
  $G^{a}_1 = A(a)$ and $G^{a}_2 = B(a)$. 
  \begin{itemize}
  \item
    At the top of $a$:s ranking, place the members of $A(a)$ in any order
  \item
    Next, any $t-1$ filler agents
  \item
    If $B(a) \neq \emptyset$, then rank these next in any order, then add $t-1$
    more filler agents. If $B(a) = \emptyset$, hop over this step.
  \item
    Next, place the slot $\sigma_a$. 
  \item
    Finally, rank all remaining agents, in any order. This includes any
    remaining fillers, all slots bar $\sigma_a$ and all real agents who are not
    acceptable to $a$. 
  \end{itemize}

  Note that, in contrast to Construction I, here we always place at least $t-1$
  fillers immediately after the last group of agents acceptable to $a$. This we
  can do because there are $2K$ fillers in total and at most two acceptable
  groups, and (\ref{eq:KII}) guarantees that $2K \geq 2(t+1) > 2(t-1)$.
  \\
  \\
  \emph{Slot agents}: Here there is no analogue in Construction I. The slot
  agent $\sigma_a$ ranks as follows:
  \begin{itemize}
  \item
    First, its real twin $a$.
  \item
    Then, the other $m-1$ slots, in any order.
  \item
    Then the $2K$ fillers, in any order.
  \item
    Then all $m-1$ real agents bar $a$, in any order.
  \end{itemize}

  The idea is that, to be matched to one's slot in $J$ simulates being single
  in $I$. This is analogous to the role of so-called \emph{dummy agents} in
  \cite{IM}.
  \\
  \\
  {\sc Claim:} $I$ has a weakly stable matching if and only if $J$ has a
  $t$-stable matching.
  \\
  \par The proof relies on four lemmas, the first three of which are direct
  adaptations of Lemmas \ref{lem:1a}-\ref{lem:1c} to the 2L-SRTI setting and
  need not be stated formally.
  \begin{itemize}
  \item
    Lemma \ref{lem:1a} holds as long as it is meaningful, i.e.: as long as the
    agents $b$ and $c$ are both acceptable to $a$.
  \item
    Lemma \ref{lem:1b} holds verbatim.
  \item
    Lemma \ref{lem:1c} is replaced with the statement that no filler is matched
    to a non-filler in a $t$-stable perfect matching of $J$.
  \end{itemize}

  These statements are proven exactly as for the original lemmas. When we refer
  to Lemmas \ref{lem:1a}-\ref{lem:1c} below, it is to these adaptations.
  
  \begin{lemma}\label{lem:1d}
    Let $M$ be any perfect matching of an instance $J$. If a slot agent
    $\sigma_a$ is matched either to $a$ or to another slot, then it cannot be
    a member of any blocking pair of strength at least $t$.
  \end{lemma}

  \begin{proof}
    Agents $a$ and the other $m-1$ slots are together the $m$ agents ranked
    highest by $\sigma_a$. Hence, $\sigma_a$ cannot be in any blocking pair of
    strength at least $m$. But $m \leq t$, by (\ref{eq:KII}).
  \end{proof}

  We can now prove the claim.
  \\
  \\
  ($\Leftarrow$) Let $M$ be a $t$-stable perfect matching of $J$. Lemma
  \ref{lem:1c} implies that a subset $M' \subset M$ is a perfect matching on
  the set of $2m$ reals and slots. Let $M_I \subseteq M'$ consist of those
  matched pairs $ab$ such that both are real and acceptable to one
  another. Note that, a priori, this need not be a perfect matching on $I$ (in
  particular, $m$ could be odd). We claim that it is weakly stable, however.

  Suppose not, and take a pair $uv$ of real agents which block weak
  stability of $M_I$. Without loss of generality, consider $u$.

  If $\pi(u) \in R$ and is acceptable to $u$,
  then it can only prefer $v$ if $v \in A(u)$ and
  $\pi(u) \in B(u)$. By Lemma \ref{lem:1a}, $u$ would gain at least $t$ by
  switching to $v$.

  Otherwise $\pi(u)$ is either $\sigma_u$ or lower ranked,
  whereas $v$ is some real agent
  acceptable to $u$. In real-agent rankings in $J$, acceptable real agents
  are separated from the highest ranked slot by $t-1$ fillers. Hence also in
  this case, $u$ gains at least $t$ by switching to $v$.

  The same analysis applies to $v$, by symmetry, and thus the pair $uv$
  would block with strength at least $t$, contradicting $t$-stability of $M$. 
  \\
  \\
  ($\Rightarrow$) Let $M_I$ be a weakly stable matching on $I$. Recall that
  $M_I$ need not be a perfect matching. We extend it to a perfect matching
  $M$ on $J$ as follows:
  \begin{itemize}
  \item
    For any real agent $a$ left unmatched in $M_I$, match it to its slot
    $\sigma_a$.
  \item
    Match all remaining slots arbitrarily. Note that there must be an even
    number left after the previous step, since $|\Sigma| = |R|$.
  \item
    Match every filler with its favourite.
  \end{itemize}
  The matching $M$ on $J$ is clearly perfect, and we claim that it is
  $t$-stable. No filler can be in a blocking pair of any strength, since each
  is matched with its favourite. No slot can be in a blocking pair of strength
  $t$ or more, since each slot is either matched with another slot or with its
  real twin, so Lemma \ref{lem:1d} applies. So finally consider a pair
  $uv$ of unmatched reals. We have to turn the argument from $(\Leftarrow$)
  around to show that, if this pair blocked $M$ with strength at least $t$,
  then they would block weak stability of $M_I$. Without loss of generality,
  consider $u$ and the same two cases as before.

  If $\pi(u) \in R$, then $\{u,\,\pi(u)\} \in M_I$. In particular,
  $\pi(u)$ must be
  acceptable to $u$. If $\pi(u)$ and $v$ were in the same $G^{u}_i$, then $u$
  could gain at most $|G^{u}_i| - 1$ by switching to $v$. But by definition of
  2L-SRTI, $|G^{u}_i| \leq 4$, and $4 \leq t$ by (\ref{eq:KII}). Thus, $v$ must
  be strictly preferable to $u$ than $\pi(u)$. 

  If $\pi(u) \in \Sigma$, it means that $\pi(u) = \sigma_u$ and $u$ is
  unmatched in
  $M_I$. Every real agent that $u$ ranks higher than $\sigma_u$ in $J$ is
  acceptable to it in $I$, and hence also in this case must being matched to
  $v$ be strictly preferable for $u$ than being unmatched in $M_I$.

  The same analysis applies to $v$, by symmetry, and shows that $u$ and $v$
  form an acceptable pair in $I$ who strictly prefer one another to their
  situation in $M_I$. This contradicts weak stability of $M_I$.
  \qed

  \subsection*{Completion of the proof of Theorem \ref{thm:B}}
  Fix $\varepsilon > 0$, $n_0$ as in the statement of the theorem and a
  polynomial-time computable function $t(n)$ such that
  $2 \leq t(n) \leq n - n^{\varepsilon}$ for all $n \geq n_0$.

  Given a 3-SAT formula $\varphi$, we can reduce the decision problem of the
  satisfiability of $\varphi$
  in polynomial time to both of the following decision
  problems for existence of a weakly stable matching:
  \begin{itemize}
  \item
    an instance $I_1$ of 2SRT, on $2m_1 = 2m_1 (\varphi)$ agents say, for some
    $m_1 \geq 2$.
  \item
    an instance $I_2$ of 2L-SRTI, on $m_2 = m_2(\varphi)$ agents say.
    Here $m_2$ need not be even. 
  \end{itemize}
  For a pair $(m_1, \, m_2)$  of positive integers, let $N = N(m_1, \, m_2)$ be
  the smallest even integer satisfying
  \begin{eqnarray}\label{eq:Nbound}
    N \geq \max \{ 2n_0, \, 8m_1, \, 2m_1 m_2, \, 2(m_2 + 1)^{1/\varepsilon} \}.
  \end{eqnarray}

  Observe that, for fixed $\varepsilon$, $N$ is polynomial in both $m_1$ and
  $m_2$. Hence $t = t\left( \frac{N(m_1, \, m_2)}{2} \right)$ can also be
  computed in polynomial time. There are two cases.
  \\
  \\
  \emph{Case 1:} $tm_1 \leq \frac{N}{2}$. Arguing as in the paragraph
  following equation (\ref{eq:nI}), we can then apply Construction I to reduce
  the instance $I_1$ to an instance $J_{1}$ of $t$-stability in polynomial
  time, which proves the theorem in this case.
  \\
  \\
  \emph{Case 2:} $tm_1 > \frac{N}{2}$. Since
  $N \geq \max \{8m_1, \, 2m_1 m_2\}$, this implies that
  $t \geq \max\{4, \, m_2\}$. Set $K := \frac{N}{2} - m_2$. Then (\ref{eq:KII})
  will be satisfied provided
  \begin{eqnarray*}
  \frac{N}{2} - m_2 \geq t\left( \frac{N}{2} \right) + 1 \;\; \stackrel{n := N/2}{\Leftrightarrow} \;\; t(n) \leq n - (m_2 + 1),
  \end{eqnarray*}
  which is true, by (\ref{eq:Nbound}), since $t(n) \leq n - n^{\varepsilon}$.
  Thus, we can apply Construction II to reduce $I_2$ to an instance
  $J_{2}$ of $t$-stability in polynomial time.
  \qed
$\;$ \\
  \par As we noted earlier, there do already exist decision problems in the
  literature, involving weak stability for roommates with incomplete lists
  (SRTI), which are known to be NP-complete. The ``strongest'' such result that
  we found, as far as it is relevant to $t$-stability, was a result of Cseh,
  Irving and Manlove \cite[Theorem~12]{CIM}:

    \begin{theorem}\label{thm:CIM}
      It is NP-complete to decide whether an SRTI instance in which every list
      has at most three agents, and is either strictly ordered or has a single
      tie of length 2, has a weakly stable matching.
    \end{theorem}

    One can verify that, if (\ref{eq:KII}) is replaced by the requirement
    \begin{eqnarray*}
      t \geq \max\{2,\,m\}, \;\;\;\;\;\; K \geq \max \left\{ t+1, \, \frac{3(t-1)}{2} \right\},
    \end{eqnarray*}
    then Construction II reduces the above decision problem to $t$-stability in
    polynomial time, provided $t(n) \leq \left( \frac{2}{3} - \varepsilon \right)n$, for any fixed $\varepsilon > 0$.
\\
\par  We needed an SRTI problem with at most two levels in each list in order
to go beyond $\frac{2}{3} n$. However, we remain stuck at
$t(n) \leq n - n^{\varepsilon}$ because of the requirement from
(\ref{eq:Nbound}) that $N$, which is the size of the instance $J$ obtained
from Construction II, is polynomial in the size of the input instance $I_2$.

From Section \ref{sect:exist2}, we know that a $t$-stable matching always exists
when $t(n) \geq n-1$, which makes the decision problem trivial. This leaves a
gap, and the most obvious question is what happens when $t(n) = n - d$, for
some fixed positive integer $d$. We have not been able to resolve this issue
yet.

\begin{question}\label{quest:dpoly}
  Is the decision problem for $(n-d)$-stability in the
  roommates problem on $K_{2n}$ in P, for every $d \geq 2$ ?
\end{question}

For obvious reasons, we shall not speculate further on the computational
complexity of $t$-stability in the range $n - t(n) \rightarrow \infty$
with $n - t(n) \leq n^{o(1)}$. 
\\
\par Beyond the decision problem, one can ask for an algorithm which locates
a $t$-stable matching when one is known to exist. In this context, we note
that the proof in Section \ref{sect:exist2} is constructive and yields a
polynomial-time algorithm for finding an $(n-1)$-stable matching in an
instance on $K_{2n}$. We see this by just running through the proof and
observing that, given an instance:
\begin{itemize}
\item
  First, one must compute $H$, a maximum matching $M_H$ and the corresponding
  sets $W$ and $U$. This pre-processing takes $O(n^{5/2})$ time \cite{MV}.
\item
  The proof then involves testing a long but finite sequence of candidate
  families, where we move onto the next family if and only if all the previous
  ones failed to produce an $(n-1)$-stable matching. This includes the basic
  test family {\bf (T)} and the five repairing families {\bf (R1)}--{\bf (R5)},
  as well as some other intermediate tests. Each such family, at
  worst,
  \par (i) involves a bounded number of parameters, for each of which there are
  $O(n)$ choices, so this is not a problem;
  \par (ii) includes, once these parameters are chosen, a perfect
  matching on a residual group of agents which can be chosen arbitrarily.
  The number of agents matched
  arbitrarily in this way could be up to $2n - O(1)$, but in every case our
  argument shows that it doesn't matter how: success or failure always depends
  on the state of the other $O(1)$ agents. Thus, one can just test a single
  matching of the irrelevant agents in each case. 
\end{itemize}
In fact, the worst case is 3-parameter families, and since testing a particular
perfect matching takes $O(n^2)$ time, this gives a naive bound of $O(n^5)$ for
the run-time. We leave it as an open problem what is optimally achievable.

  \vspace{3mm}

%\section{{\bf A threshold for almost sure existence}}\label{sect:aas}

  %  \vspace{3mm}

 %   \section{{\bf Open questions}}\label{sect:open}

   % \vspace{3mm}

\section{{\bf AI statement}}\label{sect:AI}

The proofs of the main results, Theorems \ref{thm:A} and \ref{thm:B}, were
drafted by \texttt{Claude Opus 5.5} for the author on Dec. 2 and 3
respectively, which was before we became aware of similar recent results, as
explained in Section \ref{sect:intro}. The presentation here is a considerably
modified version of these initial drafts, and represents the result of
line-by-line checking by the author, and writing of the entire manuscript. The
core ideas are unchanged from the initial drafts, however, and there is also
considerable overlap with the approaches in other recent documents. On the
other hand, ours seems to be the only paper so far that includes results for
both Questions \ref{quest:one} (existence) and \ref{quest:two} (algorithmic
complexity). Our survey of previous literature on notions related to
$t$-stability also seems to be more extensive than in other documents. Most
of this literature was also located by \texttt{Claude} after Dec. 3.

%\section*{Appendix}

%\par This appendix contains a proof of the result mentioned in Section \ref{sect:exist}.

 % Hasta la vista !

\end{document}